\documentclass[UTF-8,reqno]{amsart} 
\usepackage{enumerate}
\usepackage{tabularx,array}\usepackage{tabulary}
\usepackage{xltabular}\usepackage{xltabular}\usepackage{longtable}\usepackage{lipsum} 
\usepackage{verbatim,listings}
\usepackage{amssymb,url,color, booktabs}

\usepackage{mathrsfs}
\usepackage{amsmath}
\usepackage{verbatim}
\usepackage{fancyhdr}
\usepackage[nobysame]{amsrefs}
\BibSpec{article}{
+{}{\PrintAuthors} {author}
+{,}{ \textrm} {title}
+{.}{ \textit} {journal}
+{,}{ \textbf} {volume}
+{}{ \parenthesize} {date}
+{,}{ } {pages}
+{.}{ arXiv:} {eprint}
+{.}{} {transition}
}
\BibSpec{book}{%
+{}{\PrintAuthors} {author}
+{,}{ \textit} {title}
+{.}{ \textrm} {series} 
+{,}{ Vol.} {volume}
+{.}{ } {publisher}
+{,}{ } {date}
+{.}{} {transition}
}
\usepackage{color}
\usepackage{tikz}
\usepackage{graphicx}
\usepackage[colorlinks=true]{hyperref}
\hypersetup{
    linkcolor=blue,          
    citecolor=red,        
    filecolor=blue,      
    urlcolor=cyan
}

\numberwithin{equation}{section}

\newcommand{\be}{\begin{eqnarray}}
\newcommand{\ee}{\end{eqnarray}}
\newcommand{\ce}{\begin{eqnarray*}}
\newcommand{\de}{\end{eqnarray*}}
\newtheorem{theorem}{Theorem}[section]

\newtheorem{remark}{Remark}[section]

\newtheorem{lemma}[theorem]{Lemma}
\newtheorem{definition}{Definition}[section]
\newtheorem{proposition}[theorem]{Proposition}
\newtheorem{Examples}[theorem]{Example}
\newtheorem{corollary}[theorem]{Corollary}

\newenvironment{proof of theorem 1.4}{{\it Proof of Theorem 1.4}.}{{\hfill 	
		$\square$\hskip - \parfillskip}}
\newenvironment{proof of theorem 1.5}{{\it Proof of Theorem 1.5}.}{{\hfill 	
		$\square$\hskip - \parfillskip}}
\newenvironment{proof of theorem 1.6}{{\it Proof of Theorem 1.6}.}{{\hfill 	
		$\square$\hskip - \parfillskip}}

\makeatletter

\newcommand{\Rmnum}[1]{\expandafter\@slowromancap\romannumeral #1@}
\makeatother

\usepackage{caption}
\def\p{\partial}

\def\[{{\Big[}}
\def\]{{\Big]}}
\def\<{{\langle}}
\def\>{{\rangle}}
\def\({{\Big(}}
\def\){{\Big)}}

\def\bx{{\mathbf{x}}}

\def\min{{\mathord{{\rm min}}}}
\def\Vol{\mathord{{\rm Vol}}}

\def\={&\!\!=\!\!&}

\def\1{{\mathbf{1}}}

\def\geq{\geqslant}
\def\leq{\leqslant}
\def\ge{\geqslant}
\def\le{\leqslant}

\def\k{\kappa}

\def\p{\partial}

\def\[{{\Big[}}
\def\]{{\Big]}}
\def\<{{\langle}}
\def\>{{\rangle}}
\def\({{\Big(}}
\def\){{\Big)}}

\def\bx{{\mathbf{x}}}

\def\W{{\mathcal W}}

\def\min{{\mathord{{\rm min}}}}
\def\Vol{\mathord{{\rm Vol}}}

\def\={&\!\!=\!\!&}
\def\bt{\begin{theorem}}
\def\et{\end{theorem}}
\def\bl{\begin{lemma}}
\def\el{\end{lemma}}
\def\br{\begin{remark}}
\def\er{\end{remark}}
\def\bx{\begin{Examples}}
\def\ex{\end{Examples}}
\def\bd{\begin{definition}}
\def\ed{\end{definition}}
\def\bp{\begin{proposition}}
\def\ep{\end{proposition}}
\def\bc{\begin{corollary}}
\def\ec{\end{corollary}}

\def\geq{\geqslant}
\def\leq{\leqslant}
\def\ge{\geqslant}
\def\le{\leqslant}

 \def\R{\mathbb R}
 \def\R{\mathbb R}

\def\<{\langle} \def\>{\rangle}

\def\bpf{\begin{proof}}
\def\epf{\end{proof}}

\allowdisplaybreaks

	\tikzset{
	pattern size/.store in=\mcSize,
	pattern size = 5pt,
	pattern thickness/.store in=\mcThickness,
	pattern thickness = 0.3pt,
	pattern radius/.store in=\mcRadius,
	pattern radius = 1pt}
\makeatletter
\pgfutil@ifundefined{pgf@pattern@name@_ak5ydppfi}{
	\pgfdeclarepatternformonly[\mcThickness,\mcSize]{_ak5ydppfi}
	{\pgfqpoint{0pt}{0pt}}
	{\pgfpoint{\mcSize+\mcThickness}{\mcSize+\mcThickness}}
	{\pgfpoint{\mcSize}{\mcSize}}
	{
		\pgfsetcolor{\tikz@pattern@color}
		\pgfsetlinewidth{\mcThickness}
		\pgfpathmoveto{\pgfqpoint{0pt}{0pt}}
		\pgfpathlineto{\pgfpoint{\mcSize+\mcThickness}{\mcSize+\mcThickness}}
		\pgfusepath{stroke}
}}
\makeatother
\tikzset{every picture/.style={line width=0.75pt}} 

\begin{document}
\title{Upper bounds for anisotropic capillary Alexandrov-Fenchel deficit via integral formulas}\thanks{\it {The research is partially supported by NSFC (No.  12261105) and NSF of Zhejiang province (No. LQN26A010008)}}
\author{Jinyu Gao and Guanghan Li}

\thanks{Email address: 
	 gaojy@zstu.edu.cn; ghli@whu.edu.cn}

\address{Department of Mathematics,
	Zhejiang Sci-Tech University,
	Hangzhou 310018, China}
\address{School of Mathematics and Statistics, Wuhan University, Wuhan 430072, China.
}

\begin{abstract}
	In this paper, several sharp upper bounds for the deficit in anisotropic (and anisotropic capillary) Alexandrov–Fenchel inequalities are derived. These bounds are obtained via weighted Minkowski formulas and integral representations of Jensen's deficit.
	Weaker convexity assumptions are required for our estimates than for those based on inverse curvature flows.
	The flexibility of weighted formulas provides the derivation of inequalities for various weight functions. Furthermore, our estimates are quantitative: they include a distance term that directly measures how far the domain deviates from a reference (capillary) Wulff shape. 	We also analyze the stability of some weighted geometric inequalities.
\end{abstract}

\maketitle
\setcounter{tocdepth}{2}
\tableofcontents

\section{Introduction}\label{sec 1}

 Alexandrov-Fenchel inequality is a classical result in Convex bodies geometric \cite{book-convex-body}.  It has also been extended to $k$-convex functions  as shown in \cite{Guan-Ma-2010}*{Theorem 4.1}. For convex bodies $K,L\subset\mathbb{R}^{n+1}$ and mixed volumes $$V_{k}(K,L)=V(\underbrace{K, \cdots, K,}_{(n-k+1) \text { copies }} \underbrace{L, \cdots, L}_{k \text { copies }}),$$ with  $k=0,\cdots,n+1$, $V_{n+1}(K,L)=(n+1)\Vol(L)$, and $V_0(K,L)=(n+1)\Vol(K)$, the Alexandrov-Fenchel inequality states that \cite{book-convex-body,Xia2017}:
\begin{align}\label{equ:A-F-convex}
	 V_{j}(K,L)^{k-i} \geq V_{i}(K,L)^{k-j}V_{k}(K,L)^{j-i},\quad 0\leq i<j<k\leq n+1 ,
\end{align}
with equality holds if and only if $K$ is a rescaling and translation of $L$. In particular, when $i=0,j=1,k=n+1$, the inequality \eqref{equ:A-F-convex} reduces to the anisotropic isoperimetric inequality; more specifically, if $L$ is taken to be the unit ball $\mathbb{B}^{n+1}$, it further simplifies to the classical Euclidean isoperimetric inequality.

For $C^2$ convex bodies $K,L$, when $L=\mathbb{B}^{n+1}$, the mixed volumes are equivalent to the classical quermassintegrals.  
The Alexandrov-Fenchel inequality therefore admits proof via geometric analysis. 
Utilizing curvature flow techniques, Guan and Li \cite{Guan-Li-09} extended the Alexandrov-Fenchel inequality to weaker convexity assumptions. Specifically, they established inequality \eqref{equ:A-F-convex} for star-shaped hypersurfaces $M = \partial K$ with $H_i > 0$ (where $H_i$ denotes the $i$-th elementary symmetric function of principal curvatures), particularly for the case $k = n+1$ with $L = \mathbb{B}^{n+1}$. 

Given an arbitrary smooth convex body  $L$, taking the Wulff shape $ \W = \partial L$ establishes a correspondence between the mixed volume $ V_{i+1}(K,L) $ and the anisotropic quermassintegral $\hat{I}_{i}$ \cite{Xia2017,book-convex-body,Wei-Xiong-21}. Here 
\begin{align}\label{equ:hat-I-k}
\hat{I}_{-1}(K):=(n+1)\Vol(K),\quad	\hat{I}_i(K):=V_{i+1}(K,L):=\int_{\partial K}H^F_id\mu_{{F}},\quad i=0,\cdots n,
\end{align}
where  anisotropic $i$-th mean curvature   $H^F_i$ is defined by \eqref{equ:Hk} and the anisotropic area element $d\mu_F$  is defined by \eqref{equ:duF}.
 Therefore, the anisotropic curvature flow method provides an alternative approach to establish selected cases of the Alexandrov-Fenchel inequalities, see \cite{Xia2017,Wei-Xiong-21,Wei-Xiong-22}. Where in \cite{Xia2017}, Xia introduced the anisotropic inverse mean curvature flow, then weakened the convexity assumptions and established the Alexandrov-Fenchel inequality \eqref{equ:A-F-convex} in the case where the boundary $\partial K$ is a star-shaped mean-convex hypersurface, with parameters $k=n+1, i=1, j=2$  and $\partial L$ can be more general  convex hypersurface in \eqref{equ:A-F-convex}. 
 From this, it can be seen that anisotropic geometry is highly meaningful. Besides, it's easy to see that when $\W=\mathbb{S}^{n}$, the anisotropic case reduces to the classical Euclidean setting. Therefore, anisotropy is a generalization of the Euclidean case. 

 Besides, capillary hypersurface is also an interesting topic.  For hypersurface with $\theta$-capillary boundary in the half-space $\mathbb{R}_+^{n+1}$  (i.e., the boundary of the hypersurface intersects the boundary of the  half-space at a constant angle $\theta$), where $\mathbb{R}_+^{n+1}=\{x\in \mathbb{R}^{n+1} :\<x,E_{n+1}\>>0 \}$, and $E_{n+1}$ denotes the $(n+1)$-coordinate unit vector, there are also numerous studies in the literature that utilize   flow's methods to prove the Alexandrov-Fenchel  inequality for capillary quermassintegrals, as seen in references \cite{Wang-Weng-Xia,Mei-Wang-Weng-2024-MCF,Wang-Weng-Xia-2024-inverseMC,Hu-Wei-Yang-Zhou}, and so on. 
Using convex geometric methods rather than curvature flow techniques, Mei, Wang, Weng, and Xia \cite{Xia-arxiv} proved the Alexandrov–Fenchel inequality for capillary convex bodies admitting a broader range of contact angles. In addition, they established a correspondence between capillary quermassintegrals and mixed volumes. In \cite{Arxiv-A-F-convex}, we proved the corresponding result in the anisotropic capillary setting.

Recently, weighted Alexandrov-Fenchel and Minkowski-type inequalities have attracted considerable attention. Wu \cite{Wu-2024-weighted} established a family of weighted Alexandrov-Fenchel inequalities for star-shaped $k$-convex hypersurfaces in Euclidean space. More recently, weighted geometric inequalities involving general convex weight functions have been studied by Kwong and Wei \cite{Kwong-Wei-2026-weighted} and Wu \cite{Wu-2026-weighted} in space forms. 

In this paper, we consider two types of hypersurfaces: closed smooth hypersurfaces  $M\subset\mathbb{R}^{n+1}$ and smooth compact   hypersurface $\Sigma$ in half-space  with $\mathrm{int}(\Sigma)\subset \mathbb{R}_+^{n+1}$ and $\partial\Sigma\subset\partial\mathbb{R}_+^{n+1}$. We focus on sharp anisotropic Alexandrov-Fenchel  inequality for both closed hypersurfaces and  anisotropic capillary hypersurfaces, our results yield a number of families of sharp upper bounds for the deficit in the  Alexandrov-Fenchel type  inequalities.


 Let $\mathcal{W}\subset \mathbb{R}^{n+1}$ be a given smooth closed  convex hypersurface, all of whose principal curvatures are positive, containing the origin $O$ with a support function $F:\mathbb{S}^{n}\rightarrow\mathbb{R}_+$. The Cahn-Hoffman map associated with $F$ is given by
 \begin{align}\label{equ:Psi}
 \Psi:\mathbb{S}^n\rightarrow\mathbb{R}^{n+1},\quad	\Psi(x)=F(x)x+\nabla^{\mathbb{S}} {F}(x).
 \end{align}
 Let $\Sigma$ be a smooth compact orientable hypersurface in $\overline{\mathbb{R}_+^{n+1}}$ with boundary $\partial\Sigma\subset\partial\mathbb{R}_+^{n+1}$, which encloses a bounded domain $\widehat{\Sigma}$. Let $\nu$ be the unit normal  of $\Sigma$ pointing outward of  $\widehat{\Sigma}$. Given a constant  $\omega_0 \in(-F(E_{n+1}), F(-E_{n+1}))$, we say $\Sigma$ is an anisotropic $\omega_0$-capillary hypersurface (see \cite{Jia-Wang-Xia-Zhang2023}) if
\begin{align}
	\label{equ:w0-capillary}
	\<\Psi(\nu),-E_{n+1}\>=\omega_0,\quad \text{on}\ \partial\Sigma.
\end{align}
 When the $\omega_0$-capillary hypersurface $\Sigma$ is a convex hypersurface, we call $\widehat{\Sigma}$ the anisotropic capillary convex body.

For the convenience of description, we need a constant vector $E_{n+1}^F \in \mathbb{R}^{n+1}$ (ref. \cite{Jia-Wang-Xia-Zhang2023,Xia-arxiv}) defined as
 $$
 E_{n+1}^F= \begin{cases}\frac{\Psi\left(E_{n+1}\right)}{F\left(E_{n+1}\right)}, & \text { if } \omega_0<0, \\[5pt]
 	E_{n+1},  & \text { if } \omega_0=0,
 	\\[5pt]
  -\frac{\Psi\left(-E_{n+1}\right)}{F\left(-E_{n+1}\right)}, & \text { if } \omega_0>0.\end{cases}
 $$
 Note that $E_{n+1}^F$ is the unique vector in the direction $\Psi\left(E_{n+1}\right)$, whose scalar product with $E_{n+1}$ is 1 (see \cite{Jia-Wang-Xia-Zhang2023}*{eq. (3.2)}).

 The model example of anisotropic $\omega_0$-capillary hypersurface is the $\omega_0$-capillary Wulff shape $\W_{r_0,\omega_0}$ (see \cite{Jia-Wang-Xia-Zhang2023}) defined by \eqref{equ:crwo}, which is a part of a Wulff shape in $\overline{\mathbb{R}^{n+1}_+}$ such that the anisotropic capillary boundary condition \eqref{equ:w0-capillary} holds. 
 We denote $\mathcal{C}_{\omega_0}:=\W_{1,\omega_0}\cap\overline{\mathbb{R}^{n+1}_+}$.  
 
 Let $(\Sigma,g)$ be an  anisotropic $\omega_0$-capillary hypersurface in $\overline{\mathbb{R}^{n+1}_+}$ with boundary supported on $\partial\mathbb{R}^{n+1}_+$, where metric $g$ is induced from Euclidean space $(\mathbb{R}^{n+1},\<\cdot,\cdot\>)$. In \cite{Ding-Gao-Li-arxiv}*{Definition 6.1}, we introduced the anisotropic capillary quermassintegrals, which can be written as follows (see \cite{Ding-Gao-Li-arxiv}*{Lemma 7.6 (i)}),  
 \begin{align*}
 \mathcal{V}_{0,\omega_0}(\Sigma):=\Vol(\widehat{\Sigma}),
 \end{align*} 
 and for $0\leq k\leq n$:  
 \begin{align*}
 	\mathcal{V}_{k+1,\omega_0}(\Sigma)=
 	\frac{1}{n+1}
 	 	\int_{\Sigma}H^F_k\(F(\nu)+\omega_0\<\nu,E_{n+1}^F\>\)d\mu_g
 	,
 \end{align*}
 where 
 $d\mu_g$ is the induced volume form of the metric $g$, 
and $H_k^{{F}}(0\leq k\leq n,\,H_0^{{F}}=1,H^F_{n+1}=0)$ is the  normalized anisotropic $k$-mean curvature of $\Sigma\subset\mathbb{R}^{n+1}$ with respect to Wulff shape ${\W}$.

For consistency with closed hypersurfaces, we denote $\tilde{I}_k=(n+1)\mathcal{V}_{k+1,\omega_0}(\Sigma)$ for $k=-1,\cdots,n$,  then we have
\begin{align}\label{equ:tilde-I-k}
	\tilde{I}_{-1}=(n+1)\Vol(\widehat{\Sigma}),\quad	\tilde{I}_i=\int_{\Sigma}H^F_id\widetilde{\mu_{{F}}},\quad i=0,\cdots n,
\end{align}
where $\widetilde{d\mu_{{F}}}=\(F(\nu)+\omega_0\<\nu,E_{n+1}^F\>\)d\mu_g$.

Specifically, if we take $\W$ to be the unit sphere, then $F = 1$ on $\mathbb{S}^n$, and the anisotropic case reduces to the classical isotropic geometry, and  the anisotropic capillary quermassintegrals 
 matches the definition of  isotropic quermassintegrals \cite{Wang-Weng-Xia}*{eq.(1.8)} for  capillary hypersurfaces in the half-space.
 
 
 For notational simplicity, we occasionally use $I_k$ to denote both the anisotropic quermassintegrals $\hat{I}_k$ and the anisotropic capillary quermassintegrals $ \tilde{I}_k$ in this paper. 
 The distinction between the two should be clear from context.
 
Following the approach in  \cite{kwong-Wei-deficit} and motivated by \eqref{equ:A-F-convex} and \cite{Arxiv-A-F-convex}*{Theorem 4.3}, we first derive a formula for the difference $\varphi\left(\frac{{I}_{k-1}}{{I}_k}\right)-\varphi\left(\frac{{I}_{k-2}}{{I}_{k-1}}\right)$ for an arbitrary function $\varphi$ (see Proposition \ref{Prop:4.1}). By considering different functions $\varphi$, this formula leads to series of sharp geometric inequalities, generally of the form:
\begin{align}\label{equ:deficit+distance=integtal}
	\boxed{\ \text{deficit}+\text{distance}^2=\text{integral}\ }
\end{align}
  where the ``deficit" refers to the deficit $I_{k-1}^2-I_kI_{k-2}$ (or alternative, the ratio $\frac{I_{k-1}^2}{I_kI_{k-2}}$) from the anisotropic (capillary) Alexandrov-Fenchel inequality. The ``distance" represents a measure of how far $\Omega$ deviates from a particular reference   Wulff shape $\Omega_F$ (we denote $\Omega_F$ as the enclosed domain by $\W$,  $\Omega_F$  is still called the ``Wulff shape") or $\omega_0$-capillary Wulff shape $\widehat{\mathcal{C}}_{\omega_0}$, while ``integral" is a non-negative integral $I$ over $M$ (or $\Sigma$), which should satisfy certain convexity conditions. A key property is that the non-negative integral $I$ vanishes precisely when $M$ is a rescaled Wulff shape (or $\Sigma$ is an $\omega_0$-capillary Wulff shape). 
 
 As a particular example, we prove
 
 \begin{theorem}\label{Thm:deficit-A-F-closed}
 	Let $M=\partial\Omega$ be a smooth, closed hypersurface in $\mathbb{R}^{n+1}$ with $H_k^F\geq 0$ and $\hat{I}_k>0$. Then
 	\begin{align}
 		\frac{\hat{I}_{k-1}^2-\hat{I}_k\hat{I}_{k-2}}{\hat{I}_k}+\hat{\delta}_{2,k}\(\Omega,\frac{\hat{I}_{k-1}}{\hat{I}_k}\cdot\Omega_F\)^2=\frac{1}{k\binom{n}{k}}\int_{M}\left<\mathrm{d}\nu\circ P_{k-1}\widehat{X^{\top}},\widehat
 		{X^{\top}}\right> d\mu_{{F}},
 	\end{align}
 	where $\hat{\delta}_{2,k}\(\Omega,r\Omega_F\)=\left(\int_{M}\left(\hat{u}-r\right)^2H^F_k d\mu_{{F}}\right)^{\frac{1}{2}}$, $P_k$ is defined by \eqref{equ:P_k}, $\widehat{X^{\top}}=X-\hat{u}\nu_{{F}}$, $\hat{u}$ is anisotropic support function defined by \eqref{u-hatu}, and $\nu_{{F}}$ is anisotropic Gauss map (see Section \ref{sec 2}).
 	In particular, we have an upper bound for the deficit in the Alexandrov-Fenchel type inequality:
 	\begin{align*}
 		\frac{\hat{I}_{k-1}^2-\hat{I}_k\hat{I}_{k-2}}{\hat{I}_k}\leq\frac{1}{k\binom{n}{k}}\int_{M}\left<\mathrm{d}\nu\circ P_{k-1}\widehat{X^{\top}},\widehat
 		{X^{\top}}\right> d\mu_{{F}}.\label{equ:1.3-closed}
 	\end{align*}
 	If $H^F_k>0$, then the equality holds if and only if $M$ is a rescaled Wulff Shape.
 \end{theorem}
We remark that when $\W=\mathbb{S}^n$, Theorem \ref{Thm:deficit-A-F-closed} reduces to \cite{kwong-Wei-deficit}*{Theorem 1.1}. 
 
 \begin{theorem}\label{Thm:deficit-A-F-capillary}
 	Let $\Sigma$ be a smooth, compact, anisotropic $\omega_0$-capillary hypersurface in $\overline{\mathbb{R}_+^{n+1}}$ with $H_k^F\geq 0$ and $\tilde{I}_k>0$. Denote $\Omega=\widehat{\Sigma}$, then
 	\begin{align}
 		\frac{\tilde{I}_{k-1}^2-\tilde{I}_k\tilde{I}_{k-2}}{\tilde{I}_k}+\widetilde{\delta}_{2,k}\(\Omega,\frac{\tilde{I}_{k-1}}{\tilde{I}_k}\cdot\widehat{\mathcal{C}}_{\omega_0}\)^2=\frac{1}{k\binom{n}{k}}\int_{\Sigma}\left<\mathrm{d}\nu\circ P_{k-1}\left(\widetilde{X^{\top}}\right), \widetilde{X^{\top}}\right> d\widetilde{\mu_F},
 	\end{align}
 	where $\widetilde{\delta}_{2,k}\(\Omega,r\widehat{\mathcal{C}}_{\omega_0}\)=\left(\int_{\Sigma}\left(\tilde{u}-r\right)^2H^F_k d\widetilde{\mu_{{F}}}\right)^{\frac{1}{2}}$, $\widetilde{X^{\top}}=X-\tilde{u}\widetilde{\nu_{{F}}}$,  $\tilde{u}$ is anisotropic capillary support function defined by \eqref{u-tildeu}, and $\widetilde{\nu_{{F}}}$ 
 	is  anisotropic capillary Gauss map defined by \eqref{equ:tilde-VF}. 
 	
 	In particular, we have an upper bound for the deficit in the Alexandrov-Fenchel type inequality:
 	\begin{align}
 		\frac{\tilde{I}_{k-1}^2-\tilde{I}_k\tilde{I}_{k-2}}{\tilde{I}_k}\leq\frac{1}{k\binom{n}{k}}\int_{\Sigma}\left<\mathrm{d}\nu\circ P_{k-1}\left(\widetilde{X^{\top}}\right), \widetilde{X^{\top}}\right> d\widetilde{\mu_F}.
 	\end{align}
 	If $H^F_k>0$, then the equality holds if and only if $\Sigma$ is an $\omega_0$-capillary Wulff shape.
 \end{theorem}

 Additional sharp upper bounds for the deficit in anisotropic (capillary) Alexandrov–Fenchel inequalities are presented in Theorem \ref{Thm:4.3}, Corollary \ref{Cor:4.4}, and Theorems \ref{Thm:4.5}$\thicksim$\ref{Thm:4.7}; see Remark \ref{RK:4.2} and Table \ref{table:1} for a summary. When   $\W=\mathbb{S}^n$, these results for closed hypersurfaces coincide with those in \cite[Theorems 4.3$\thicksim$4.7]{kwong-Wei-deficit}, and they also hold in the anisotropic capillary setting.
 Our approach, based on weighted Minkowski integral formulas, yields improved quantitative estimates and, in some cases, exact equalities.
  
 
 As an application of Theorems \ref{Thm:deficit-A-F-closed} and \ref{Thm:deficit-A-F-capillary}, we establish stability results of the following inequalities. For a closed convex hypersurface $M\subset\mathbb{R}^{n+1}$, we have
 \begin{align}\label{equ:1.4-closed}
 	\int_{M} H_n^F|X|_G^2 d \mu_F-\frac{n+1}{\hat{\omega}_n} \hat{I}_{n-1}^2+n \hat{I}_{n-2} \geq 0,
 \end{align}
where   $\hat{\omega}_n=(n+1){\Vol(\Omega_F)}$, and $|X|_{G}^2=G(\nu_F)\(X,X\)$ is the anisotropic metric with respect to Wulff shape $\W$ (see Section \ref{sec 2}); and for a convex compact anisotropic $\omega_0$-capillary hypersurface  $\Sigma\subset\overline{\mathbb{R}^{n+1}_+}$,
 \begin{align}\label{equ:1.4-capillary}
 	\int_{\Sigma} H_n^F|X|_{\tilde{G}}^2 d \widetilde{\mu_F}-\frac{n+1}{\tilde{\omega}_n} \tilde{I}_{n-1}^2+n \tilde{I}_{n-2} \geq 0,
 \end{align}
 where $\tilde{\omega}_n={(n+1)}{\Vol(\widehat{\mathcal{C}}_{\omega_0})}$,  $|X|_{\tilde{G}}^2=\tilde{G}(\widetilde{\nu_F})\(X,X\)$ is the anisotropic metric with respect to new Wulff shape $\widetilde{\W}=\mathcal{T}(\W)$ , and
 $$\mathcal{T}:x\rightarrow x+\omega_0E_{n+1}^F,\quad
 \text{for}\  x\in \mathbb{R}^{n+1} ,$$ is a translation transformation.
  \begin{corollary}\label{Cor:1.2-closed}
  	Let $M=\partial \Omega$ be a smooth, closed, convex hypersurface in $\mathbb{R}^{n+1}$. Then
\begin{align*}
	 n \hat{\delta}_2\left(\Omega, \frac{\hat{I}_{n-1}}{\hat{\omega}_n}\cdot\Omega_F\right)^2 \leq \int_{M} H_n^F|X|_G^2 d \mu_F-\frac{n+1}{\hat{\omega}_n} \hat{I}_{n-1}^2+n \hat{I}_{n-2},
\end{align*} 
 where $\hat{\delta}_2(\cdot,\cdot):=\hat{\delta}_{2,n}(\cdot,\cdot)$. The equality holds if and only if $M$ is a rescaled Wulff shape.
  \end{corollary}
   \begin{corollary}\label{Cor:1.2-capillary}
  	Let $\Sigma$ be a smooth, compact, convex, anisotropic $\omega_0$-capillary hypersurface in $\overline{\mathbb{R}_+^{n+1}}$. Denote $\Omega=\widehat{\Sigma}$, then
  	\begin{align*}
  		n \tilde{\delta}_2\left(\Omega, \frac{\tilde{I}_{n-1}}{\widetilde{\omega}_n}\cdot \widehat{\mathcal{C}}_{\omega_0}\right)^2 \leq \int_{\Sigma} H_n^F|X|_{\tilde{G}}^2 d \widetilde{\mu_F}-\frac{n+1}{\widetilde{\omega}_n} \tilde{I}_{n-1}^2+n \tilde{I}_{n-2},
  	\end{align*} 
  	where $\tilde{\delta}_2(\cdot,\cdot):=\tilde{\delta}_{2,n}(\cdot,\cdot)$. The equality holds if and only if $\Sigma$ is an $\omega_0$-capillary Wulff shape.
  \end{corollary}
 
 Inspired by \cite{kwong-Wei-deficit}, in Section \ref{sec 7}, we will provide another proof of \eqref{equ:1.4-closed} and \eqref{equ:1.4-capillary} by using a completely different method based on the analysis of the anisotropic (capillary) support function on the $\W$ (or $\mathcal{C}_{\omega_0}$), which additionally offers an explicit interpretation of the deficit in \eqref{equ:1.4-closed} (or \eqref{equ:1.4-capillary}) in terms of the anisotropic (capillary) $L^2$ distance from the Wulff shape $\frac{I_{n-1}}{\hat{\omega}_n}\cdot \W$ (or $\omega_0$-capillary Wulff shape $\frac{I_{n-1}}{\tilde{\omega}_n}\cdot\mathcal{C}_{\omega_0}$). The results state as follows:
  \begin{theorem}\label{Thm:1.3-closed}
  	Let $M=\partial \Omega$ be a smooth, closed, convex hypersurface in $\mathbb{R}^{n+1}$. Then
  	\begin{align*}
  		(n+1) \hat{\delta}_2\left(\Omega, \frac{\hat{I}_{n-1}}{\hat{\omega}_n}\cdot\Omega_F\right)^2 =\int_{M} H_n^F|X|_G^2 d \mu_F-\frac{n+1}{\hat{\omega}_n} \hat{I}_{n-1}^2+n \hat{I}_{n-2}.
  	\end{align*} 
  \end{theorem}
  \begin{theorem}\label{Thm:1.3-capillary}
  	Let $\Sigma$ be a smooth, compact, convex, anisotropic $\omega_0$-capillary hypersurface in $\overline{\mathbb{R}_+^{n+1}}$. Denote $\Omega=\widehat{\Sigma}$, then
  	\begin{align*}
  		(n+1) \tilde{\delta}_2\left(\Omega, \frac{\tilde{I}_{n-1}}{\widetilde{\omega}_n}\cdot \widehat{\mathcal{C}}_{\omega_0}\right)^2 =\int_{\Sigma} H_n^F|X|_{\tilde{G}}^2 d \widetilde{\mu_F}-\frac{n+1}{\widetilde{\omega}_n} \tilde{I}_{n-1}^2+n \tilde{I}_{n-2}.
  	\end{align*} 
  \end{theorem}
 
 We remark that, if $\W=\mathbb{S}^{n}$, Theorem \ref{Thm:1.3-closed} reduces to Theorem 1.3 of \cite{kwong-Wei-deficit}.  Moreover, Theorem \ref{Thm:1.3-closed} and \ref{Thm:1.3-capillary} serve  a dual purpose: they strengthen inequalities \eqref{equ:1.4-closed} and \eqref{equ:1.4-capillary}.

The rest of this paper is organized as follows. In Section \ref{sec 2}, we briefly introduce some preliminaries of  anisotropic geometric quantities and anisotropic capillary geometric quantities.
In Section \ref{sec 5}, we derive an integral identity involving the anisotropic (capillary) support function and anisotropic $k$-mean curvature, which serves as a foundation for our subsequent results. 
In Section \ref{sec 6}, we  establish sharp upper bounds for the deficit in the anisotropic (capillary) 
Alexandrov-Fenchel inequality, using a weighted Minkowski integral formula. 
In Section \ref{sec 7}, we analyze the stability of a weighted geometric inequality, presenting an alternative
proof via analysis of the anisotropic (capillary) support function on the Wulff shape (or $\omega_0$-capillary Wulff shape). 

\section{Preliminary}\label{sec 2}
\subsection{The Wulff shape and dual Minkowski norm}
Let $F$ be a smooth positive function on the standard sphere $(\mathbb{S}^n, g^{\mathbb{S}^n} ,\nabla^{\mathbb{S}})$ such that the matrix
\begin{equation}\label{equ:A_F>0}
A_{F}(x)~=~\nabla^{\mathbb{S}}\nabla^{\mathbb{S}} {F}(x)+F(x)g^{\mathbb{S}^n}, 
\quad x\in \mathbb{S}^n,
\end{equation}
is positive definite on $  \mathbb{S}^n$,
where 
 $g^{\mathbb{S}^n}$ denotes the round metric on $\mathbb{S}^n$.
  Then there exists a unique smooth  convex hypersurface $\W$ defined by
\begin{align*}
\W=\{\Psi(x)|\Psi(x):=F(x)x+\nabla^{\mathbb{S}} {F}(x),~x\in \mathbb{S}^n\},
\end{align*}
whose support function is given by $F$ and the principal radii matrix is $A_F$ (see \cite{Xia2017}). We call $\W$ the Wulff shape determined by the function $F\in C^{\infty}(\mathbb{S}^n)$. When $F$ is a constant, the Wulff shape is just a round sphere.

The smooth function $F$ on $\mathbb{S}^n$ can be extended  to a $1$-homogeneous function on $\mathbb{R}^{n+1}$ by
\begin{equation*}
F(x)=|x|F({x}/{|x|}), \quad x\in \mathbb{R}^{n+1}\setminus\{0\},
\end{equation*}
and setting $F(0)=0$. Then it is easy to show that $\Psi(x)=DF(x)$ for $x\in \mathbb{S}^n$, where $D$ denotes the standard gradient on $\mathbb{R}^{n+1}$.


The homogeneous extension $F$ defines a Minkowski norm on $\mathbb{R}^{n+1}$, that is, $F$ is a norm on $\mathbb{R}^{n+1}$ and $D^2(F^2)$ is uniformly positive definite on $\mathbb{R}^{n+1}\setminus\{0\}$ (see \cite{Xia-phd}). We can define a dual Minkowski norm $F^0$ on $\mathbb{R}^{n+1}$ by
\begin{align*}
F^0(\xi):=\sup_{x\neq 0}\frac{\langle x,\xi\rangle}{{F}(x)},\quad \xi\in \mathbb{R}^{n+1}.
\end{align*}
We call $\W$ the unit Wulff shape since
 $$\W=\{x\in \R^{n+1}: F^0(x)=1\}.$$
A Wulff shape of radius $r_0$ centered at $x_0$ is given by
\begin{align*}
	\W_{r_0}(x_0)=\{x\in\mathbb{R}^{n+1}:F^0(x-x_0)=r_0\}.
\end{align*}
An $\omega_0$-capillary Wulff shape of radius $r_0$ (see \cite{Jia-Wang-Xia-Zhang2023}) is given by
\begin{align}\label{equ:crwo}
	\W_{r_0,\omega_0}(E):=\{x\in\overline{\mathbb{R}_+^{n+1}}:F^0(x-r_0\omega_0E)=r_0\},
\end{align}
 which is a part of a Wulff shape cut by a hyperplane  $\{x_{n+1}=0\}$, here $E$ should satisfy $\<E,E_{n+1}\>=1$ which guarantees that  $\W_{r_0,\omega_0}(E)$ satisfies anisotropic capillary boundary condition \eqref{equ:w0-capillary}. We know $E-E_{n+1}^F\in \partial\overline{\mathbb{R}^{n+1}_+}$, since $\<E_{n+1},E_{n+1}^F\>=1$. If there is no confusion, we often take $E=E_{n+1}^F$ and we just write $\W_{r_0,\omega_0}:=\W_{r_0,\omega_0}(E^F_{n+1})$ in this paper.

\subsection{Anisotropic  curvature}
Let $(M,g,\nabla)\subset\mathbb{R}^{n+1}$ be a closed smooth hypersurface  and $(\Sigma,g,\nabla)\subset \overline{\mathbb{R}^{n+1}_+}$ be a smooth compact hypersurface with $\partial\Sigma\subset\partial\mathbb{R}^{n+1}_+$. 

The anisotropic Gauss map of $M$ (or $\Sigma$)  is defined by \begin{align*}\nu_F: M (\text{or} \ \Sigma)\to&  \W\\
X\mapsto& \Psi(\nu(X))=F(\nu(X))\nu(X)+\nabla^\mathbb{S} F(\nu(X)).\end{align*}
If $\Sigma$ is an $\omega_0$-capillary hypersurface. The anisotropic capillary Gauss map of $\Sigma$ is defined by
\begin{align}
	\label{equ:tilde-VF}
	\widetilde{\nu_{{F}}}(X)=\mathcal{T}\circ\nu_{{F}}(X)=\nu_{F}(X)+\omega_0E_{n+1}^F.
\end{align}

The anisotropic principal curvatures $\k^F=(\k^F_1,\cdots, \k^F_n)$ of $M$ (or $\Sigma$) with respect to $\W$ at $X\in M$ (or $X\in \Sigma$)  are defined as the eigenvalues of
 \begin{align}\label{equ:S_F}
S_F=\mathrm{d}\nu_F=\mathrm{d}(\Psi\circ\nu)=A_F\circ \mathrm{d}\nu : T_XM (\text{or}\ T_X \Sigma)\to T_{\nu_F(X)} \W.
\end{align}

We define the normalized $k$-th elementary symmetric function $H^F_k=\sigma_k(\kappa^F)/\binom{n}{k}$ of the anisotropic principal curvature $\kappa^F$:
\begin{align}\label{equ:Hk}
H^F_k:=\binom{n}{k}^{-1}\sum_{1\leq {i_1}<\cdots<{i_k}\leq n} \kappa^F_{i_1}\cdots \kappa^F_{i_k},\quad k=1,\cdots,n,
\end{align}
where $\binom{n}{k}=\frac{n!}{k!(n-k)!}$.
Setting $H^F_{0}=1$ and $H^F_{n+1}=0$ 
for convenience. To simplify the notation, from now on, we use  $\sigma_k$ to denote function $\sigma_k(\kappa^F)$ of the anisotropic principal curvatures, if there is no confusion.

 The following important operator $P_k$ introduced in \cite{HL08} is defined by
\begin{align} \label{equ:P_k}
	& P_k=\sigma_k I-\sigma_{k-1} S_F+\cdots+(-1)^k S_F^k, \quad k=0, \cdots, n.
\end{align}
Obviously, $P_n=0$,
$
P_k=\sigma_k I-P_{k-1} S_F,\ k=1,\cdots,n$, and   $\mathrm{d}\nu\circ P_k$ is symmetric for each $k$.


\subsection{New metric and anisotropic formulas}\label{subsec 2.3}
There are new metric on $M$ (or $\Sigma$) and $\mathbb{R}^{n+1}$, which were introduced by Andrews in \cite{And01} and reformulated by Xia in \cite{Xia13}.  This new Riemannian metric $G$ with respect to $F^0$ (or $\W$) on $\mathbb{R}^{n+1}$ is defined as
\begin{align}
	\label{equ:G}
	G(\xi)(V,W):=\sum_{\alpha,\beta=1}^{n+1}\frac{\partial^2 \frac12(F^0)^2(\xi)}{\partial \xi^\alpha\partial \xi^\beta} V^\alpha W^\beta, \quad\hbox{ for } \xi\in \mathbb{R}^{n+1}\setminus \{0\}, V,W\in T_\xi{\mathbb{R}^{n+1}}.
\end{align}
The third order derivative of $F^0$ gives a $(0,3)$-tensor
\begin{equation}
	\label{equ:Q}
	Q(\xi)(U,V,W):=\sum_{\alpha,\beta,\gamma=1}^{n+1} Q_{\alpha\beta\gamma}(\xi)U^\alpha V^\beta W^\gamma:=\sum_{\alpha,\beta,\gamma=1}^{n+1} \frac{\partial^3(\frac12(F^0)^2)(\xi)}{\partial \xi^\alpha \partial \xi^\beta \partial \xi^\gamma}U^\alpha V^\beta W^\gamma,
\end{equation}
for $\xi\in \mathbb{R}^{n+1}\setminus \{0\},$ $U,V,W\in T_\xi{\mathbb{R}^{n+1}}.$

When we restrict the metric $G$ to $\mathcal{W}$,  the $1$-homogeneity of $F^0$ implies that
\begin{eqnarray*}
	&G(\xi)(\xi,\xi)=1,  \quad G(\xi)(\xi, V)=0, \quad \hbox{ for } \xi\in \W,\  V\in T_\xi \W.
	\\&Q(\xi)(\xi, V, W)=0, \quad \hbox{ for } \xi\in\W,\  V, W\in \mathbb{R}^{n+1}.
\end{eqnarray*}
For a smooth hypersurface $M\subset\mathbb{R}^{n+1}$ (or $\Sigma\subset\overline{\mathbb{R}_+^{n+1}}$), since $\nu_F(X)\in \W$ for $X\in M$  (or $X\in \Sigma$), we have
\begin{align}
	&G(\nu_F)(\nu_F,\nu_F)=1, \quad G(\nu_F)(\nu_F, V)=0, \quad \hbox{ for } V\in T_X M (\text{or}\ T_X\Sigma),\nonumber
	\\
	&Q(\nu_F)(\nu_F, V, W)=0, \quad \hbox{ for } V, W\in \mathbb{R}^{n+1}.\label{equ:Q_0}
\end{align}	
This means  $\nu_F(X)$ is perpendicular to $T_X M$ (or $T_X \Sigma$) with respect to the metric $G(\nu_F)$.
Then the Riemannian metric $\hat{g}$ on $M$ (or $\Sigma$)  can be defined as
\begin{eqnarray*}
	\hat{g}(X):=G(\nu_F(X))|_{T_X M(\text{or }\ T_X\Sigma)}, \quad X\in M(\text{or}\ \Sigma).
\end{eqnarray*}

We denote by $\hat{D}$ and $\hat{\nabla}$ the Levi-Civita connections of $G$ on $\mathbb{R}^{n+1}$ and $\hat{g}$ on $M$ (or $\Sigma$) respectively,
denote by $\hat{g}_{ij}$ and $\hat{h}_{ij}$ the first and second fundamental form of $(M, \hat{g})$ (or $(\Sigma, \hat{g})$), that is
$$\hat{g}_{ij}=G(\nu_F(X))(\p_i X, \p_j X),\quad \hat{h}_{ij}=G(\nu_F(X))(\hat{D}_{\p_i }\nu_F, \p_j X).$$
Denote by $\{\hat{g}^{ij}\}$ the inverse matrix of $\{\hat{g}_{ij}\}$, we can reformulate $\k^F$ as  the  eigenvalues of $\{\hat{h}_j^i\}=\{\hat{g}^{ik}\hat{h}_{kj}\}$.
It is direct to see that for $M=\W$, we have $\nu_F(\W)=X(\W)$, $\hat{h}_{ij}=\hat{g}_{ij}$ and $\kappa^F=(1,\cdots,1)$. For $\Sigma=\mathcal{C}_{\omega_0}\subset\mathcal{T}(\W)$, we have $\nu_F(\Sigma)=\mathcal{T}^{-1}\nu_{{F}}=X(\Sigma)-\omega_0E_{n+1}^F$, then  $\kappa^F=(1,\cdots,1)$. And in this case we denote $\mathring{g}:=G(\mathcal{T}^{-1}{\xi})|_{T_{{\xi}}\mathcal{C}_{\omega_0}}$ (for ${\xi}\in\mathcal{C}_{\omega_0}$) is the Riemannian metric on $\mathcal{C}_{\omega_0}$, we denote by $\mathring{\nabla}$ the Levi-Civita connection of $\mathring{g}$.

The anisotropic Gauss-Weingarten type formula and the anisotropic Gauss-Codazzi type equation are as follows.
\begin{lemma}[\cite{Xia13}*{Lemma 2.5}] \label{lem2-1}
	\begin{eqnarray}
		\partial_i\partial_j X=-\hat{h}_{ij}\nu_F+\hat{\nabla}_{\partial_i } \partial_j+\hat{g}^{kl}A_{ijl}\partial_kX; \;\;\;\hbox{ (Gauss formula)}\label{equ:Gauss-formula}
		\end{eqnarray}
		\begin{eqnarray}\label{Weingarten}
		\partial_i \nu_F=\hat{g}^{jk}\hat{h}_{ij}\partial_k X;\;\; \hbox{ (Weingarten formula) }
	\end{eqnarray}
		 $$\hat{R}_{i j k \ell}=\hat{h}_{i k} \hat{h}_{j \ell}-\hat{h}_{i \ell} \hat{h}_{j k}+\hat{\nabla}_{\partial_{\ell}} A_{j k i}-\hat{\nabla}_{\partial_k} A_{j \ell i}+A_{j k}^m A_{m \ell i}-A_{j \ell}^m A_{m k i} ;\quad	\text{(Gauss equation)}$$
	\begin{eqnarray}\label{Codazzi}
		\hat{\nabla}_k\hat{h}_{ij}+\hat{h}_j^lA_{lki}=\hat{\nabla}_j\hat{h}_{ik}+\hat{h}_k^lA_{lji}. \;\;\hbox{ (Codazzi equation) }
	\end{eqnarray}
	Here, $\hat{R}$ is the Riemannian curvature tensor of $\hat{g}$ and  $A$ is a $3$-tensor
	\begin{eqnarray}\label{AA}
	A_{ijk}=-\frac12\left(\hat{h}_i^l Q_{jkl}+\hat{h}_j^l Q_{ilk}-\hat{h}_k^l Q_{ijl}\right),
	\end{eqnarray} where $Q_{ijk}=Q(\nu_F)(\partial_i X, \partial_j X, \partial_k X)$. Note that the $3$-tensor $A$ on $(\Sigma,\hat{g})\to (\mathbb{R}^{n+1},G)$ depends on $\hat{h}_i^j$. It is direct to see that $Q$ is totally symmetric in all three indices, while $A$ is only symmetric for the first two indices.
\end{lemma}
Here $X$ and $\nu_F$ can be regarded as vector-valued functions in $\mathbb{R}^{n+1}$ with a fixed Cartesian coordinate. Hence, the terms $\partial_i\partial_j X$ and $\partial_i \nu_F$ are understood as the usual partial derivative on vector-valued functions. 

The case $\Sigma=\mathcal{C}_{\omega_0}$ is the most important case which will be used in this paper. Similar to \cite{Xia-2017-convex}*{Proposition 2.2}, we rewrite Lemma \ref{lem2-1} in this case.

\begin{lemma}\label{lemma:Gauss-Weingarten}
	 Let $X \in \mathcal{C}_{\omega_0}\subset\mathcal{T}(\W)=\W+\omega_0E_{n+1}^F$.  We  have $\nu_{{F}}=\mathcal{T}^{-1}(X)$, $\partial_iX=\partial_i(\mathcal{T}^{-1}(X))$, $\mathring{g}_{ij}(X)=\hat{g}_{ij}(\mathcal{T}^{-1}(X))$ with $\{e_i=\partial_iX\}_{i=1}^n\in T_X{\mathcal{C}_{\omega_0}}=T_{\mathcal{T}^{-1}(X)}\W$.
$$
A_{i j k}=-\frac{1}{2} Q_{i j k}=-\frac{1}{2} Q(\mathcal{T}^{-1}(X))\left(\partial_i X, \partial_j X, \partial_k X\right),
$$
and
\begin{align}\label{equ:Qjikl-syms}
	\mathring{\nabla}_i Q_{j k l}=\mathring{\nabla}_j Q_{i k l} .
\end{align}
The Gauss-Weingarten formula and the Gauss equation are as follows:
\begin{align}
	\partial_i \partial_j X & =-\mathring{g}_{i j} \mathcal{T}^{-1}(X)+\mathring{\nabla}_{\partial_i} \partial_j-\frac{1}{2} \mathring{g}^{k l} Q_{i j l} \partial_k X ; \text { (Gauss formula) } \nonumber\\
	\partial_i \nu_F & =\partial_i X ; \text { (Weingarten formula) }\nonumber \\
	\mathring{R}_{i j k l} & =\mathring{g}_{i k} \mathring{g}_{j l}-\mathring{g}_{i l} \mathring{g}_{j k}+\frac{1}{4} \mathring{g}^{p m} Q_{j k p} Q_{m l i}-\frac{1}{4} \mathring{g}^{p m} Q_{j l p} Q_{m k i}. \text { (Gauss equation) }\label{equ:R=}
\end{align}
\end{lemma}
\subsection{Anisotropic support function and  area element}
Let $\< X,\nu \> $ be the support function of $X\in M$(or $X\in \Sigma$), and $\hat{u}:=G(\nu_F)(\nu_F,X)$ be the anisotropic support function of $X$ with respect to $F$(or $\W$). Then we have (see e.g. \cite{Xia2017})
\begin{equation}
	\label{u-hatu}
	\hat{u}=\frac{\<X,\nu\>}{F(\nu)}.
\end{equation}
Similar to \eqref{u-hatu}, since  $DF^0(DF(x))=\frac{x}{F(x)}$ (see e.g. \cite{Xia-phd}), we obtain
\begin{align}\label{equ:G(vF,Y)=<v,Y>/F}
	G(\nu_F)(\nu_F,Y)=\<DF^0(DF(\nu)),Y\>=\<\frac{\nu}{F(\nu)},Y\>=\frac{\<Y,\nu\>}{F(\nu)},
\end{align}
for any $Y\in \mathbb{R}^{n+1}$.

For $X$ in an anisotropic $\omega_0$-capillary hypersurface $\Sigma$, the anisotropic capillary support function (see \cite{Jia-Wang-Xia-Zhang2023} and \cite{Ding-Gao-Li-arxiv}*{eq. (2.17)}) is 
\begin{align}
	\label{u-tildeu}
	\tilde{u}=\frac{\<X,\nu\>}{F(\nu)+\omega_0\<\nu,E_{n+1}^F\>}=\frac{\hat{u}}{1+\omega_0G(\nu_{{F}})\(\nu_{{F}},E_{n+1}^F\)}.
\end{align}

Let us define the anisotropic area element of $M$ (or $\Sigma$) as 
\begin{align}\label{equ:duF}
	{\rm d}\mu_F:=F(\nu){\rm d}\mu_g.
\end{align}
The anisotropic area of $\Sigma$ is given by
\begin{align}
	\label{equ:F-area}
	|\Sigma |_F=\int_{\Sigma} {\rm d}\mu_F.
\end{align}

For  anisotropic $\omega_0$-capillary hypersurface $\Sigma$, the anisotropic capillary area element of $\Sigma$ defined by
$${\rm d}\widetilde{\mu_F}:=\(F(\nu)+\omega_0\<\nu,E_{n+1}^F\>\){\rm d}\mu_g.$$
\subsection{Weighted Minkowski formula and Jensen deficit}
There holds the following weighted anisotropic Minkowski integral formulas for closed hypersurface  and  $\omega_0$-capillary hypersurface.
\begin{proposition}[\cite{Gao-Li-2024}*{Theorem 1.5}]\label{lemma:hminkow}
	For any smooth closed hypersurface $M\subset \mathbb{R}^{n+1}$, let $f$ be a smooth function on $M$. We have
	\begin{align}
		\int_M fH_{k-1}^F d\mu_{F}=\int_{M}f\hat{ u}H_k^Fd\mu_F-\frac{1}{k\binom{n}{k}}\int_{M}\< \nabla f, P_{k-1}(\widehat{X^{\top}})\> d\mu_{F},
		\label{equ:2.4-closed}
	\end{align}
	where $k=1,\cdots,n$, 
	$\nabla$ denotes the covariant derivative on $(M,g)$.
\end{proposition}

Given an anisotropic $\omega_0$-capillary hypersurface $\Sigma$ and $\Xi\in T\Sigma$ defined by \cite{Arxiv,Ding-Gao-Li-arxiv} as:
\begin{align*}
	\Xi&:=F(\nu)\widehat{X^{\top}}+\omega_0\<E_{n+1}^F,\nu\>X^{\top}-\omega_0\<X,\nu\>(E_{n+1}^F)^{\top}\nonumber
	\\
	&=F(\nu)X-\<X,\nu\>\nu_F+\omega_0\<E_{n+1}^F,\nu\>X^{\top}-\omega_0\<X,\nu\>(E_{n+1}^F)^{\top}
	\\
	&=F(\nu)X-\<X,\nu\>\nu_F+\omega_0\<E_{n+1}^F,\nu\>X-\omega_0\<X,\nu\>E_{n+1}^F,
\end{align*}
where $X^{\top}:=X-\<X,\nu\>\nu$, we can check that 
\begin{align}
    \widetilde{X^{\top}}:=&X-\tilde{u}\widetilde{\nu_{{F}}}=X-\frac{\<X,\nu\>}{F(\nu)+\omega_0\<\nu,E_{n+1}^F\>}\cdot\(\nu_{{F}}+\omega_0E_{n+1}^F\)    \nonumber
    \\
    =&\frac{\Xi}{F(\nu)+\omega_0\<\nu,E_{n+1}^F\>}.\label{equ:XT-capillary}
\end{align}
Then putting it into \cite{Arxiv}*{Theorem 1.3}, we have
\begin{proposition}[\cite{Arxiv}]\label{lemma:hminkow-w0}
	Let $\omega_0 \in\left(-F\left(E_{n+1}\right), F\left(-E_{n+1}\right)\right)$ and  $(\Sigma,g,\nabla) \subset \overline{\mathbb{R}_{+}^{n+1}}$ be a $C^2$ compact anisotropic $\omega_0$-capillary hypersurface. Then for any smooth function $f$ on $\Sigma$, there holds
	\begin{align}\label{equ:2.4-capillary}
		\int_{\Sigma} fH_{k-1}^F d\widetilde{\mu_{F}}=\int_{\Sigma}f\tilde{ u}H_k^Fd\widetilde{\mu_F}-\frac{1}{k\binom{n}{k}}\int_{\Sigma}\< \nabla f, P_{k-1}(\widetilde
		{X^{\top}})\> d\widetilde{\mu_{F}},
	\end{align}
	where $k=1,\cdots,n.$ 
\end{proposition}
We remark that, comparing \eqref{equ:2.4-closed} and \eqref{equ:2.4-capillary}, we observe that they share a similar form. 

The following identity, which will be needed in subsequent proofs, is established in \cite[eq. (3.22)]{Gao-Li-2024} and \cite[eq. (3.8)]{Arxiv}.
\begin{align}
	\nabla \hat{ u}=&F(\nu )^{-1}\mathrm{d}\nu (X^{\top}-\hat{ u}\nabla^{\mathbb{S}}F\circ \nu)=\frac{\mathrm{d}\nu\left(\widehat{X^{\top}}\right)}{F(\nu)},
	\label{equ:grad uhat}
	\\
	\nabla\tilde{u}
	=&\left(F(\nu)+\omega_0\<E_{n+1}^F,\nu\>\right)^{-2}\mathrm{d}\nu(\Xi)
	=\frac{\mathrm{d}\nu\left(\widetilde{X^{\top}}\right)}{F(\nu)+\omega_0\<E_{n+1}^F,\nu\>}.\label{equ:du=dv(Xi)}
\end{align}

When $f=1$ in Proposition \ref{lemma:hminkow} and \ref{lemma:hminkow-w0}, it reduces to the classical anisotropic (capillary) Minkowski formula:
\begin{lemma}[He--Li, 2008, \cite{HL08}*{Lemma 4.1}] \label{lemma:Minkowski}
	Assume  $(M,g) \subset {\mathbb{R}^{n+1}}$ is a $C^2$ smooth closed hypersurface. 
	Then for  $0 \leq k \leq n-1$, it holds
	\begin{align}\label{equ:Minkow}
		\int_{M} H_{k}^F-H_{k+1}^F\hat{ u} ~d\mu_F=0.
	\end{align}
	
\end{lemma}

\begin{lemma}[Jia--Wang--Xia--Zhang, 2023, \cite{Jia-Wang-Xia-Zhang2023}*{Theorem 1.3}] \label{lemma:Minkowski-capillary}
	Assume  $(\Sigma,g) \subset \overline{\mathbb{R}_{+}^{n+1}}$ is a $C^2$ compact anisotropic $\omega_0$-capillary hypersurface, where $\omega_0 \in\left(-F\left(E_{n+1}\right)\right.,$ $\left.F\left(-E_{n+1}\right)\right)$.
	 Then for  $0 \leq k \leq n-1$, it holds
	\begin{align}\label{equ:Minkow-capillary}
		\int_{\Sigma} H_{k}^F-H_{k+1}^F\tilde{ u} ~d\widetilde{\mu_F}=0.
	\end{align}
	
\end{lemma}
It is worth observing that \eqref{equ:Minkow} and \eqref{equ:Minkow-capillary} are analogous in form.

We also need following basic formula for the deficit in Jensen's inequality, which is derived from the integral form of the remainder in Taylor's theorem. 
 \begin{lemma}[Kwong--Wei, 2025,  \cite{kwong-Wei-deficit}*{Lemma 2.2}]\label{lemma:2.2}
 	Let $(\Omega, m)$ be a probability	 space, and let $u: \Omega \rightarrow \mathbb{R}$ be a bounded measurable function with $I=\operatorname{Range}(u)$, assumed to be an interval. Define $\bar{u}=\int_{\Omega}$ udm, and let $\psi: I \rightarrow \mathbb{R}$ be a $C^{2}$ function. Then 	
 	\begin{align*}
    \int_{\Omega} \psi(u) d m-\psi(\bar{u})=\int_{\Omega} \int_{\bar{u}}^{u(x)}
     \psi^{''}(t)(u(x)-t) ~dt d m
 	\end{align*}
 	In particular, 	
 	$$
 	\begin{aligned}
 		\frac{1}{2} \inf _I \psi^{\prime \prime} \int_{\Omega}(u(x)-\bar{u})^2 d m & \leq \int_{\Omega} \psi(u) d m-\psi\left(\int_{\Omega} u d m\right) \\
 		& \leq \frac{1}{2} \sup _I \psi^{\prime \prime} \int_{\Omega}(u(x)-\bar{u})^2 d m.
 	\end{aligned}
 	$$
 \end{lemma}

\section{An integral identity involving the anisotropic support function and the $k$-th anisotropic mean curvature}\label{sec 5}
In this section, we derive a general integral identity involving anisotropic (capillary) support function and the $k$-th anisotropic  mean curvature. 

To quantify the deviation of $\Omega$ from a reference (capillary) Wulff shape, we define the following weighted anisotropic $L^2$ distance and weighted anisotropic capillary $L^2$ distance.
 \begin{definition}\label{def:delta-hat}
 	Let $\Omega$ be a domain in $\mathbb{R}^{n+1}$ with a smooth boundary $M=\partial \Omega$, where the $k$-th anisotropic mean curvature $H_k^F \geq 0$. Let $r$ be a positive constant number. We define the weighted anisotropic $L^{2}$ distance $\hat{\delta}_{2, k}$ between $\Omega$ and $r \Omega_F$ ($r\Omega_F$ is the enclosed domain by $\W_r(O)$) as
\begin{align}\label{equ:hat-delat-km}
    \hat{\delta}_{2 , k}\left(\Omega, r\Omega_F\right):=\left(\int_{M}|\hat{u}-r|^{2} H_k^F d \mu_F\right)^{\frac{1}{2}},
\end{align}
where $\hat{u}$ denotes the anisotropic support function of $M$.

 \end{definition}

 \begin{definition}\label{def:delta-tilde}
 	Let $\Sigma$  be an anisotropic $\omega_0$-capillary hypersurface  in $\overline{\mathbb{R}^{n+1}_+}$ with $\Omega=\widehat{\Sigma}$, where the $k$-th anisotropic mean curvature $H_k^F \geq 0$. Let $r$ be a positive constant number. We define the weighted anisotropic capillary $L^{2}$ distance $\tilde{\delta}_{2 , k}$ between $\Omega$ and $r\cdot\widehat{\mathcal{C}}_{\omega_0}=\widehat{\W_{r,\omega_0}}$ as
 	$$
 	\tilde{\delta}_{2 , k}\left(\Omega, r\widehat{\mathcal{C}}_{\omega_0}\right):=\left(\int_{\Sigma}|\tilde{u}-r|^{2} H_k^F d \widetilde{\mu_F}\right)^{\frac{1}{2}},
 	$$
 	where $\tilde{u}$ denotes the anisotropic capillary support function of $\Sigma$. 	
 \end{definition}
We remark that Definitions \ref{def:delta-hat} and \ref{def:delta-tilde} share a similar structure. 
 When $\W=\mathbb{S}^n$, the weighted anisotropic $L^2$ distance reduces to  the classical weighted  $L^2$ distance introduced in \cite[Definition 3.1]{kwong-Wei-deficit} (see also \cite[eq. (7.120)]{book-convex-body} for the case $k=n$).
 
 For closed hypersurface  $M=\partial \Omega$, the average of $\hat{u}$ with respect to the anisotropic area measure of $M$ is given by $\bar{u}=\frac{\int_{M} \hat{u} d \mu_F}{\int_{M} d \mu_F}=$ $\frac{(n+1)|\Omega|}{|M|_F}$. Thus, when $k=0$, the anisotropic variance of $\hat{u}$ is equal to the squared distance $\hat{\delta}_{2,0}^2$ between  $\Omega$ and  rescaled Wulff shape  $\frac{(n+1)|\Omega|}{|M|_F}\Omega_F$:
 \begin{align*}
 	\mathrm{Var}(\hat{u}) = \frac{1}{|M|_F} \int_{M} (\hat{u} - \bar{u})^2 \, d\mu_F = \frac{1}{|M|_F} \hat{\delta}_{2,0} \left( \Omega,  \frac{(n+1)|\Omega|}{|M|_F}\Omega_F \right)^2.
 \end{align*}

 For anisotropic $\omega_0$-capillary hypersurface  $\Sigma$ with $\Omega=\widehat{\Sigma}$, the average of $\tilde{u}$ with respect to the anisotropic capillary area measure of $\Sigma$ is given by $\bar{u}=\frac{\int_{\Sigma} \tilde{u} d \widetilde{\mu_F}}{\int_{\Sigma} d \widetilde{\mu_F}}=$ $\frac{(n+1)|\Omega|}{|\Sigma|_F+\omega_0|\widehat{\partial\Sigma}|}$. Thus, when $k=0$, the anisotropic variance of $\tilde{u}$ is equal to the squared distance $\tilde{\delta}_{2,0}^2$ between  $\Omega$ and  an $\omega_0$-capillary Wulff shape  $\frac{(n+1)|\Omega|}{|\Sigma|_F+\omega_0|\widehat{\partial\Sigma}|}\widehat{\mathcal{C}}_{\omega_0}$:
 \begin{align*}
 	\mathrm{Var}(\tilde{u}) = \frac{1}{|\Sigma|_F+\omega_0|\widehat{\partial\Sigma}|} \int_{\Sigma} (\tilde{u} - \bar{u})^2 \, d\widetilde{\mu_F} = \frac{1}{|\Sigma|_F+\omega_0|\widehat{\partial\Sigma}|} \tilde{\delta}_{2,0} \left( \Omega,  \frac{(n+1)|\Omega|}{|\Sigma|_F+\omega_0|\widehat{\partial\Sigma}|}\widehat{\mathcal{C}}_{\omega_0} \right)^2.
 \end{align*}
 
Given a Wulff shape $\W$, let us also define the anisotropic $L^2$ distance between two convex bodies in $\mathbb{R}^{n+1}$ with respect to Wulff shape $\W$, which is an extension  of classical $L^2$ distance \cite{book-convex-body}*{eq. (7.120)}. If $K_1$ and $K_2$ are convex bodies in $\mathbb{R}^{n+1}$ with anisotropic support functions $\hat{u}_{K_1}$ and $\hat{u}_{K_2}$, respectively, regarded as functions defined on $\W$, then their anisotropic $L^2$ distance is defined as follows : 
 \begin{align*}
 	\hat{\delta}_2^{\W}(K_1, K_2) :=& \left( \int_{\W} (\hat{u}_{K_1}(\xi) - \hat{u}_{K_2}(\xi))^2 \, F(\nu)d \mu_{\W} \right)^{\frac{1}{2}} := \|\hat{u}_{K_1} - \hat{u}_{K_2}\|_{\hat{L}^2(\W)}
    \\    =&\left(\int_{\mathbb{S}^n}\left(\frac{s_{K_1}}{s_{\W}}-\frac{s_{K_2}}
    {s_{\W}}\right)^2s_{\W}\cdot \sigma_n(\lambda_{\W})d\mu_{\mathbb{S}^n}\right)^{\frac{1}{2}}, 
 \end{align*}
 where $\nu$ also denote the unit outer normal of $\xi\in\W$ (since $T_\xi\W=T_XM$ for $\xi=\nu_{{F}}(X)$), and $d\mu_{\W}$ is the induced volume of $\W\subset\mathbb{R}^{n+1}$. And function $s_K$ on $\mathbb{S}^n$ denotes the support function of  $K$ or $\partial K$, $\lambda_{\W}$ denotes the principal radii of $\W$, the measure $s_{\W}\cdot \sigma_n(\lambda_{\W})d\mu_{\mathbb{S}^n}$ is called the \textbf{cone-volume measure} of $\W$.
 
 For a convex hypersurface $(M,g)$ in $\mathbb{R}^{n+1}$ with $\partial \Omega=M$, since  $d\mu_{\W} = \det(\mathrm{d}\nu_{{F}})\, d\mu_g=H^F_n \, d\mu_g$, the anisotropic weighted $L^2$ distance $\hat{\delta}_{2,n}$ is the anisotropic $L^2$ distance between $\Omega$ and rescaled Wulff shape: 
 \begin{align*}
 	\hat{\delta}_{2,n}(\Omega, r\Omega_F) = \hat{\delta}_2(\Omega, r\Omega_F).
 \end{align*}
  Given a Wulff shape $\W$ and the constant $\omega_0$, we also define the anisotropic capillary $L^2$ distance between two anisotropic capillary convex bodies in $\overline{\mathbb{R}^{n+1}_+}$ with respect to Wulff shape $\W$ and $\omega_0$. 
  If $K_1$ and $K_2$ are anisotropic capillary convex bodies in $\overline{\mathbb{R}^{n+1}_+}$ with anisotropic capillary support functions $\tilde{u}_{K_1}$ and $\tilde{u}_{K_2}$, respectively, regarded as functions defined on ${\mathcal{C}}_{\omega_0}$, then their anisotropic capillary $L^2$ distance is defined as follows : 
 \begin{align}
 	\tilde{\delta}_2(K_1, K_2) :=& \left( \int_{\mathcal{C}_{\omega_0}} (\tilde{u}_{K_1}(\xi) - \tilde{u}_{K_2}(\xi))^2 \, \left(F(\nu)+\omega_0\<\nu,E_{n+1}^F\>\right)d \mu_{\mathcal{C}_{\omega_0}} \right)^{\frac{1}{2}}\nonumber
 	\\
 	 := &\|\tilde{u}_{K_1} - \tilde{u}_{K_2}\|_{\tilde{L}^2(\mathcal{C}_{\omega_0})}, \label{equ:L2-capillaary}
 \end{align}
 where $\nu$ also denote the unit outer normal of $\xi\in\mathcal{C}_{\omega_0}$ (since $T_\xi\mathcal{C}_{\omega_0}=T_X\Sigma$ for $\xi=\widetilde{\nu_{{F}}}(X)$), and $d\mu_{\mathcal{C}_{\omega_0}}$ is the induced volume of $\mathcal{C}_{\omega_0}\subset\overline{\mathbb{R}^{n+1}_+}\subset\mathbb{R}^{n+1}$.
 
 For a convex hypersurface $(\Sigma,g)$ in $\overline{\mathbb{R}^{n+1}_+}$ with $\Omega=\widehat{\Sigma}$, since  $d\mu_{\mathcal{C}_{\omega_0}} = \det(\mathrm{d}\widetilde{\nu_{{F}}})d\mu_g=H^F_n \, d\mu_g$, the anisotropic capillary weighted $L^2$ distance $\tilde{\delta}_{2,n}$ is the anisotropic capillary $L^2$ distance between $\Omega$ and an $\omega_0$-capillary  Wulff shape: 
 \begin{align*}
 	\tilde{\delta}_{2,n}(\Omega, r\widehat{\mathcal{C}}_{\omega_0}) = \tilde{\delta}_2(\Omega, r\widehat{\mathcal{C}}_{\omega_0}).
 \end{align*}

Given the similarities and connections between anisotropic geometric quantities and those of anisotropic capillary hypersurfaces (as discussed in Section \ref{sec 2}), the remainder of this paper will focus on the proof and discussion of the anisotropic capillary case, while the corresponding results for anisotropic closed hypersurfaces can be derived through analogous arguments. 

 In the following result, we prove a relationship between an anisotropic (capillary)  curvature integral weighted by an arbitrary function $\varphi$ of the anisotropic (capillary) support function $\hat{u}$ (or $\tilde{u}$) and the anisotropic (capillary) curvature integrals $I_k$. By further imposing convexity or concavity conditions on $\varphi$, we can obtain more elegant inequalities \eqref{equ:3.4-closed},  \eqref{equ:3.5-closed}, \eqref{equ:3.4-capillary}, and \eqref{equ:3.5-capillary}. 
 For classical Euclidean setting, integral formulas involving $H_k$ and specific functions of support function have been considered by, for example,  \cite{Alencar,kwong-Wei-deficit}.   We extend Minkowski-type theorem for closed hypersurface in \cite{kwong-Wei-deficit}*{Theorem 3.1} to anisotropic hypersurface and anisotropic capillary hypersurface.  
 \begin{theorem}\label{Thm:3.1-closed}
 	 Let $M=\partial\Omega$ be a smooth, closed hypersurface in  $\mathbb{R}^{n+1}$ with $H^F_k \geq 0, \int_{M} H^F_k d \mu_F>0$, and let $\varphi$ be a $C^{2}$ function on  $\operatorname{Range}(\hat{u})$. Then for $0\leq k\leq n$, the following holds: 
 \begin{align}\label{equ:3.2-closed}
 	\int_{M} H^F_k \varphi(\hat{u}) d \mu_F=\hat{I}_k \varphi\left(\frac{\hat{I}_{k-1}}{\hat{I}_k}\right)+\int_{M} H^F_k(x) \int_{\frac{\hat{I}_{k-1}}{\hat{I}_k}}^{\hat{u}(x)} \varphi^{\prime \prime}(t)(\hat{u}(x)-t) d t d \mu_F.
 \end{align} 
 In particular:
 
 (1) We have 
 \begin{align}
 	\hat{I}_k \varphi\left(\frac{\hat{I}_{k-1}}{\hat{I}_k}\right) & +\frac{1}{2}\left(\min _I \varphi^{\prime \prime}\right) \hat{\delta}_{2, k}\left(\Omega, \bar{u}\cdot \Omega_F\right)^2 \leq \int_{M} H^F_k \varphi(\hat{u}) d \mu_F 
 	\nonumber
 	\\
 	& \leq \hat{I}_k \varphi\left(\frac{\hat{I}_{k-1}}{\hat{I}_k}\right)+\frac{1}{2}\left(\max _I \varphi^{\prime \prime}\right) \hat{\delta}_{2, k}\left(\Omega, \bar{u}\cdot \Omega_F\right)^2,
 	\label{equ:3.3-closed}
 \end{align} 
 where $I=\operatorname{Range}(\hat{u})$ and $\bar{u}=\frac{\hat{I}_{k-1}}{\hat{I}_k}$.
 
 (2) If $\varphi$ is convex, then 
 \begin{align}
 	\label{equ:3.4-closed}
 	\int_{M} H^F_k \varphi(\hat{u}) d \mu_F \geq \hat{I}_k \varphi\left(\frac{\hat{I}_{k-1}}{\hat{I}_k}\right).
 \end{align} 
 If $H^F_k>0$ and $\varphi$ is strictly convex, then equality holds if and only if $M$ is a rescaled Wulff shape.
 
 (3) If $\varphi$ is concave, then
 \begin{align}\label{equ:3.5-closed}
 	\int_{M} H^F_k \varphi(\hat{u}) d \mu_F \leq \hat{I}_k \varphi\left(\frac{\hat{I}_{k-1}}{\hat{I}_k}\right).
 \end{align} 
 If $H^F_k>0$ and $\varphi$ is strictly concave, then equality holds if and only if $M$ is a rescaled Wulff shape.
 \end{theorem}
 
 \begin{theorem}\label{Thm:3.1-capillary}
 	Let $\Sigma$ be a smooth, compact, anisotropic $\omega_0$-capillary hypersurface in the half-space  $\overline{\mathbb{R}^{n+1}_+}$ with $H^F_k \geq 0, \int_{\Sigma} H^F_k d \widetilde{\mu_F}>0, \Omega=\widehat{\Sigma}$, and let $\varphi$ be a $C^{2}$ function on $\operatorname{Range}(\tilde{u})$.  Then for $0\leq k\leq n$, the following holds: 
   \begin{align}\label{equ:3.2-capillary}
 		\int_{\Sigma} H^F_k \varphi(\tilde{u}) d \widetilde{\mu_F}=\tilde{I}_k \varphi\left(\frac{\tilde{I}_{k-1}}{\tilde{I}_k}\right)+\int_{\Sigma} H^F_k(x) \int_{\frac{\tilde{I}_{k-1}}{\tilde{I}_k}}^{\tilde{u}(x)} \varphi^{\prime \prime}(t)(\tilde{u}(x)-t) d t d \widetilde{\mu_F}.
 	\end{align} 
 	In particular:
 	
 	(1) We have 
 	\begin{align}
 		\tilde{I}_k \varphi\left(\frac{\tilde{I}_{k-1}}{\tilde{I}_k}\right) & +\frac{1}{2}\left(\min _I \varphi^{\prime \prime}\right) \tilde{\delta}_{2, k}\left(\Omega, \bar{u}\widehat{\mathcal{C}}_{\omega_0}\right)^2 \leq \int_{\Sigma} H^F_k \varphi(\tilde{u}) d \widetilde{\mu_F} 
 		\nonumber
 		\\
 		& \leq \tilde{I}_k \varphi\left(\frac{\tilde{I}_{k-1}}{\tilde{I}_k}\right)+\frac{1}{2}\left(\max _I \varphi^{\prime \prime}\right) \tilde{\delta}_{2, k}\left(\Omega, \bar{u}\widehat{\mathcal{C}}_{\omega_0}\right)^2,
 		\label{equ:3.3-capillary}
 	\end{align} 
 	where $I=\operatorname{Range}\tilde{u}$ and $\bar{u}=\frac{\tilde{I}_{k-1}}{\tilde{I}_k}$.
 	
 	(2) If $\varphi$ is convex, then 
 	\begin{align}
 		\label{equ:3.4-capillary}
 		\int_{\Sigma} H^F_k \varphi(\tilde{u})~ d \widetilde{\mu_F} \geq \tilde{I}_k \varphi\left(\frac{\tilde{I}_{k-1}}{\tilde{I}_k}\right).
 	\end{align} 
 	If $H^F_k>0$ and $\varphi$ is strictly convex, then equality holds if and only if $\Sigma$ is an $\omega_0$-capillary Wulff shape.
 	
 	(3) If $\varphi$ is concave, then
 	\begin{align}\label{equ:3.5-capillary}
 		\int_{\Sigma} H^F_k \varphi(\tilde{u})~ d \widetilde{\mu_F} \leq \tilde{I}_k \varphi\left(\frac{\tilde{I}_{k-1}}{\tilde{I}_k}\right).
 	\end{align} 
 	If $H^F_k>0$ and $\varphi$ is strictly concave, then equality holds if and only if $\Sigma$ is an $\omega_0$-capillary Wulff shape.
 \end{theorem}
 Theorem \ref{Thm:3.1-capillary} is proved here; Theorem \ref{Thm:3.1-closed} can be established analogously.
  \begin{proof}[Proof of Theorem \ref{Thm:3.1-capillary}]
  By the Minkowski formula \eqref{equ:Minkow-capillary} and Lemma \ref{lemma:2.2} applied to the probability measure $\frac{H^F_k d \widetilde{\mu_F}}{\tilde{I}_k}$, we have 
 $$
 \begin{aligned}
	\frac{\int_{\Sigma} H^F_k \varphi(\tilde{u}) d \widetilde{\mu_F}}{\tilde{I}_k} & =\varphi\left(\frac{\int_{\Sigma} H^F_k \tilde{u} d \widetilde{\mu_F}}{\tilde{I}_k}\right)+\frac{1}{\tilde{I}_k} \int_{\Sigma} H^F_k(x) \int_{\frac{\int_{\Sigma} H^F_k \tilde{u} d \widetilde{\mu_F}}{\tilde{I}_k}}^{\tilde{u}(x)} \varphi^{\prime \prime}(t)(\tilde{u}(x)-t) d t d \widetilde{\mu_F} \\
 	& =\varphi\left(\frac{\tilde{I}_{k-1}}{\tilde{I}_k}\right)+\frac{1}{\tilde{I}_k} \int_{\Sigma} H^F_k(x) \int_{\frac{\tilde{I}_{k-1}}{\tilde{I}_k}}^{\tilde{u}(x)} \varphi^{\prime \prime}(t)(\tilde{u}(x)-t) d t d \widetilde{\mu_F}.
 \end{aligned}
 $$ 
 From this \eqref{equ:3.2-capillary} follows.
 
 It also follows that for $I=\operatorname{Range}(\tilde{u})$ and $\bar{u}=\frac{\tilde{I}_{k-1}}{\tilde{I}_k}$ is the average of $\tilde{u}$ with respect to $\frac{H^F_k d \widetilde{\mu_F}}{\tilde{I}_k}$, 
 $$
 \begin{aligned}
 	\tilde{I}_k \varphi\left(\frac{\tilde{I}_{k-1}}{\tilde{I}_k}\right) & +\frac{1}{2} (\min _I \varphi^{\prime \prime} )\int_{\Sigma} H^F_k(\tilde{u}-\bar{u})^2 d \widetilde{\mu_F} \leq \int_{\Sigma} H^F_k \varphi(\tilde{u}) d \widetilde{\mu_F} \\
 	& \leq \tilde{I}_k \varphi\left(\frac{\tilde{I}_{k-1}}{\tilde{I}_k}\right)+\frac{1}{2} (\max _I \varphi^{\prime \prime} )\int_{\Sigma} H^F_k(\tilde{u}-\bar{u})^2 d \widetilde{\mu_F},
 \end{aligned} $$ 
 which is equivalent to \eqref{equ:3.3-capillary}.
 
 In particular, if $\varphi$ is convex, then 
 \begin{align}\label{equ:3.6-capillary}
 	\int_{\Sigma} H^F_k \varphi(\tilde{u}) d \widetilde{\mu_F} \geq \tilde{I}_k \varphi\left(\frac{\tilde{I}_{k-1}}{\tilde{I}_k}\right).
 \end{align} 
 Furthermore, if $H^F_k>0$ and $\varphi$ is strictly convex and the equality in \eqref{equ:3.6-capillary} holds, then $\tilde{u}$ must be constant by the equality case of Jensen's inequality. It follows that $\Sigma$ is an $\omega_0$-capillary Wulff shape (since \cite{Arxiv}*{Lemma 3.4}). The proof for the case where $\varphi$ is concave  follows similarly.
\end{proof}

The anisotropic inner and outer radii  \cite{Xia13,book-convex-body} of closed hypersurface $M=\partial\Omega$ relative to Wulff shape $\W=\partial\Omega_F$ are defined as 
\begin{align}
	\hat{r}(M):&=sup\{t>0|t\Omega_F+y\subset\Omega\text{\ for some\ }y\in\mathbb{R}^{n+1}\},
	\label{equ:r-hat}
	\\
	\hat{R}(M):&=inf\{t>0|\Omega\subset t\Omega_F+y\text{\ for some\ }y\in\mathbb{R}^{n+1}\}.
	\label{equ:R-hat}
\end{align}
We remark that when $\W=\mathbb{S}^n$, the anisotropic outer radius reduces to the classical circumradius. 

In analogy, for an anisotropic $\omega_0$-capillary hypersurface $\Sigma$, its anisotropic capillary inner and outer radii relative to the $\omega_0$-capillary Wulff shape $\mathcal{C}_{\omega_0}$ are defined   respectively by
\begin{align}
	\tilde{r}(\Sigma):&=sup\{t>0|t\widehat{\mathcal{C}}_{\omega_0}+y\subset\widehat{\Sigma}\text{\ for some\ }y\in\mathbb{R}^{n}=\partial\overline{\mathbb{R}^{n+1}_+}\},
	\label{equ:r-tilde}
	\\
	\tilde{R}(\Sigma):&=inf\{t>0|\widehat{\Sigma}\subset t\widehat{\mathcal{C}}_{\omega_0}+y\text{\ for some\ }y\in\mathbb{R}^{n}=\partial\overline{\mathbb{R}^{n+1}_+}\}.
	\label{equ:R-tilde}
\end{align}
 \begin{remark}
 	By the compactness of $M,\Sigma$, and $\W$, the maximizers or minimizers $y$ in \eqref{equ:r-hat}$\thicksim$\eqref{equ:R-tilde} are attainable. 
    It can be verified that the optimal translation vectors in \eqref{equ:R-hat} and \eqref{equ:R-tilde} are unique. We denote this unique vector collectively as $y^*$,  and refer to it as the \textbf{anisotropic exocenter}. 
    
    The optimal translation vectors $y$ in \eqref{equ:r-hat} or \eqref{equ:r-tilde} need not be unique, however if $M$ or $\Sigma$ are  convex hypersurface, then the optimal translation vectors in
\eqref{equ:r-hat} or \eqref{equ:r-tilde} are unique.  We denote this unique vector collectively by $A^*$, and call it the \textbf{anisotropic incenter}.     
 \end{remark}
 The uniqueness of  $y^*$ in \eqref{equ:R-tilde} is proved here; the rest follow by analogous arguments.
 	
 	We know that $\widehat{\Sigma}\subset \tilde{R}(\Sigma)\widehat{\mathcal{C}}_{\omega_0}+y^*:=\widehat{A}$, where the capillary Wulff shape $A$ is given by $$A=\tilde{R}(\Sigma){\mathcal{C}}_{\omega_0}+y^*=\{X\in\overline{\mathbb{R}^{n+1}_+}:F^0\left(X-y^*-\omega_0\tilde{R}(\Sigma)E_{n+1}^F\right)= \tilde{R}(\Sigma)\}. $$
 	Suppose another vector  $y'\in\partial\overline{\mathbb{R}^{n+1}_+}$ also satisfies $\widehat{\Sigma}\subset \tilde{R}(\Sigma)\widehat{\mathcal{C}}_{\omega_0}+y':=\widehat{B}$.  We need to prove that $y^*=y'$. 
 	
 	Set $a=\omega_0\tilde{R}(\Sigma)E_{n+1}^F+y^*, b=\omega_0\tilde{R}(\Sigma)E_{n+1}^F+y'$. Then for any $X\in \widehat{A}\cap \widehat{B}$, we have 
 	\begin{align*}
 		F^0(X-a)\leq \tilde{R}(\Sigma),\quad F^0(X-b)\leq \tilde{R}(\Sigma). 
 	\end{align*}
 	Applying 1-homogeneity and the triangle inequality for the $F^0$-norm yields
 	\begin{align*}
 		F^0\left(X-\frac{a+b}{2}\right)\leq& \frac{1}{2}F^0(X-a)+\frac{1}{2}F^0(X-b)
 		\\
 		\leq& \frac{\tilde{R}(\Sigma)}{2}+\frac{\tilde{R}(\Sigma)}{2}=\tilde{R}(\Sigma),\quad X\in \widehat{A}\cap \widehat{B}.
 	\end{align*}
    A necessary condition for equality in the above inequality is    $X\in A\cap  B$. Therefore, if  $X\in (\widehat{A}\cap \widehat{B})-( A \cap  B)$, we obtain the strict inequality $F^0(X-\frac{a+b}{2})<\tilde{R}(\Sigma)$. 
    
    If $p\in\Sigma\cap A$, then, by the definition of the minimizer of the outer radius, 
      $p$ is the point such that $\max_{x\in\Sigma}F^0(x-a)$ is attained. Consequently, $\<DF^0(p-a),e_i\>=0$ for every $e_i\in T_{p}\Sigma$,  which implies $T_p\Sigma=T_pA$. Similarly, if   $p\in\Sigma\cap B$, then $T_p\Sigma=T_pB$.
     
 	Assume $y'\neq y^*$. Strict convexity of $A$ and the fact that $B=A+(y'-y^*)$, imply $T_pA\neq T_pB$  for any $p\in  A\cap  B$, hence $\Sigma\cap (A\cap B)=\emptyset$. Thus  $\widehat{\Sigma}\subset(\widehat{A}\cap \widehat{B})-( A \cap  B)$, yielding 
 	 $$F^0(X-\frac{a+b}{2})< \tilde{R}(\Sigma),\quad\forall X\in\widehat{\Sigma},$$
 	 i.e., $\Sigma\subset \mathrm{int}\left(\tilde{R}(\Sigma)\cdot \mathcal{C}_{\omega_0}+\frac{y^*+y'}{2}\right)$. 
 	Consequently, there exists  $0<c<1$ such that \begin{align*}
 		\Sigma\subset& c\left(\tilde{R}(\Sigma)\cdot \widehat{\mathcal{C}}_{\omega_0}+\frac{y^*+y'}{2}\right)\\ =&\left\lbrace X\in\overline{\mathbb{R}^{n+1}_+}:F^0\left(X-c\tilde{R}(\Sigma)(\omega_0E_{n+1}^F+\frac{y^*+y'}{2\tilde{R}(\Sigma)})\right)\leq c\tilde{R}(\Sigma)\right\rbrace ,
 	\end{align*} 
 	which is an  $\omega_0$-capillary Wulff shape with radius $c\tilde{R}(\Sigma)< \tilde{R}(\Sigma)$, contradicting the maximality of $\tilde{R}(\Sigma)$.  Hence $y^*=y'$.
 	
The following lemma will also be needed:
 \begin{lemma}\label{Lemma:R=maxu}
 (1)	For closed hypersurface $M$, suppose anisotropic exocenter $y^*=O$,  we have 
 	\begin{align}
 		\label{equ:u<R-closed}
 		 \hat{R}(M)=\max_{X\in M}|\hat{u}(X)|.
 	\end{align}
 	(2)	For compact anisotropic $\omega_0$-capillary hypersurface $\Sigma$, suppose anisotropic exocenter $y^*=O$,  we have 
 	\begin{align}
 		\label{equ:u<R-capillary}
 		\tilde{R}(\Sigma)=\max_{X\in \Sigma}\tilde{u}(X).
 	\end{align}
 \end{lemma}
 \begin{proof}
 (1) Since $M$ is a compact hypersurface,  by the definition of $\hat{R}:=\hat{R}(M)$, we know that, there exists  a point $X_0\in M\cap\hat{R} \W$, satisfies $T_{X_0}M=T_{X_0}(\hat{R}\W)$. This means that $M$ and $\hat{R}\W$ have the same anisotropic normal at $X_0$:
 \begin{align*}
 	\nu_F(X_0)=\frac{X_0}{\hat{R}},
 \end{align*}
 then the anisotropic support function of $\Sigma$ at $X_0$ is 
 \begin{align}
 	\hat{u}(X_0)=&G(\nu_{{F}}(X_0))\(\nu_{{F}}(X_0),X_0\) 	\nonumber
 	\\
 	=&G(\nu_{{F}}(X_0))\(\nu_{{F}}(X_0),\hat{R}\nu_{{F}}(X_0)\)\nonumber
 	\\
 	=&\hat{R}.\label{equ:uX-0=R-closed}
 \end{align} 
 
 Besides, for any $X\in M$, denote $\hat{\rho}(X)$ the radius of the unique  Wulff shape $\hat{\rho}(X)\W$ passing through the point $X\in M$. Then $\hat{\rho}(X)\leq\hat{R}$ for any $X\in M$.
 Since $X\in \hat{\rho}(X)\W$, we have $F^0\left(X\right)=\hat{\rho}(X)$. From Cauchy-Schwarz inequality (see e.g., \cite{He-Li-Ma-Ge-2009}*{Proposition 2.4} or \cite{Jia-Wang-Xia-Zhang2023}*{eq. (2.1)}), we   can calculate that
 \begin{align}
 	\left|\hat{u}(X)\right|=\frac{\left|\<X,\nu\>\right|}{F(\nu)}
 	\leq  \frac{F^0\left(X\right)F(\nu)}{F(\nu)}
 	=\hat{\rho}(X)\leq \hat{R}.	\label{equ:u<r-closed}
 \end{align}
 
 Combining \eqref{equ:uX-0=R-closed} with \eqref{equ:u<r-closed},
 we have \eqref{equ:u<R-closed}

 (2) Since ${\Sigma}$ is a compact hypersurface, then by the definition of $\tilde{R}:=\tilde{R}(\Sigma)$, we know that, there exist point $X_0\in\Sigma\cap\tilde{R} \mathcal{C}_{\omega_0}$, satisfies $T_{X_0}\Sigma=T_{X_0}(\tilde{R}\mathcal{C}_{\omega_0})$. This means that $\Sigma$ and $\tilde{R}\mathcal{C}_{\omega_0}$ have the same anisotropic normal at $X_0$:
 \begin{align*}
 	\nu_F(X_0)=\frac{X_0-\tilde{R}\omega_0E_{n+1}^F}{\tilde{R}},
 \end{align*}
 then the anisotropic support function of $\Sigma$ at $X_0$ is 
 \begin{align*}
 	\hat{u}(X_0)=&G(\nu_{{F}}(X_0))\(\nu_{{F}}(X_0),X_0\) 	
 	\\
 	=&G(\nu_{{F}}(X_0))\(\nu_{{F}}(X_0),\tilde{R}\nu_{{F}}(X_0)+\tilde{R}\omega_0E_{n+1}^F\)
 	\\
 	=&\tilde{R}+\tilde{R}\omega_0G(\nu_{{F}}(X_0))\(\nu_{{F}}(X_0),E_{n+1}^F\).
 \end{align*} 
 From \eqref{u-tildeu}, we obtain
 \begin{align}\label{equ:uX-0=R}
 	\tilde{u}(X_0)=\frac{\hat{u}(X_0)}{1+\omega_0G(\nu_{{F}}(X_0))\(\nu_{{F}}(X_0),E_{n+1}^F\)}=\tilde{R}.
 \end{align}

Besides, for any $X\in\Sigma$, denote $\tilde{\rho}(X)$ the radius of the unique $\omega_0$-capillary Wulff shape $\W_{\tilde{\rho}(X),\omega_0}(E_{n+1}^F)$ passing through the point $X\in\Sigma$. 
Then $\tilde{\rho}(X)\leq\tilde{R}$ for any $X\in\Sigma$.
 	Since $X\in \W_{\tilde{\rho}(X),\omega_0}(E_{n+1}^F)$, we have $F^0\left(X-\tilde{\rho}(X)\omega_0E_{n+1}^F\right)=\tilde{\rho}(X)$. From Cauchy-Schwarz inequality, we   can calculate that
 	\begin{align*}
 		\<X,\nu\>=&\<X-\tilde{\rho}(X)\omega_0E_{n+1}^F+\tilde{\rho}(X)\omega_0E_{n+1}^F,\nu\>
 		\\
 		\leq & F^0\left(X-\tilde{\rho}(X)\omega_0E_{n+1}^F\right)\cdot F(\nu)+\omega_0\tilde{\rho}(X)\<E_{n+1}^F,\nu\>
 		\\
 		=&\tilde{\rho}(X)F(\nu)+\tilde{\rho}(X)\omega_0\<E_{n+1}^F,\nu\>.
 	\end{align*}
 	 By \eqref{u-tildeu}, we have
 	 \begin{align}
 	 	\label{equ:u<r}
 	 	\tilde{u}\leq \tilde{\rho}(X)\leq \tilde{R}.
 	 \end{align}
 	 
 	 Combining \eqref{equ:uX-0=R} with \eqref{equ:u<r},
 	 we have \eqref{equ:u<R-capillary}. 
 \end{proof}

 As  immediate consequences of Theorem \ref{Thm:3.1-closed} and Theorem \ref{Thm:3.1-capillary}, we obtain a sharp lower bound on the anisotropic outer radius of an anisotropic $k$-convex domain, without requiring the star-shapedness condition, which extends the result in \cite{kwong-Wei-deficit}*{Corollary 3.2}. Besides, we obtain a sharp lower bound on the anisotropic capillary outer radius of an anisotropic $k$-convex, star-shaped  (i.e., $\<X,\nu\>>0$, which implies $\tilde{u}> 0$),  anisotropic $\omega_0$-capillary hypersurface.
 
 
\begin{corollary}\label{cor:3.2}
	 (1) Let $M=\partial \Omega$ for a smooth domain $\Omega \subset \mathbb{R}^{n+1}$, with the origin chosen to be the anisotropic exocenter $y^*$. 
	 If $H^F_k>0$ on $M$  for $0\leq k\leq n$, then 
 \begin{align}\label{equ:3.7-closed}
 \hat{R}(M) \geq \frac{\hat{I}_{k-1}}{\hat{I}_k}.
 \end{align}
 Equality holds in \eqref{equ:3.7-closed} if and only if $M$ is a rescaled Wulff shape.
 
 (2) Let $\Sigma $ be an anisotropic $\omega_0$-capillary hypersurface,  for a smooth domain $\widehat{\Sigma}=\Omega \subset \overline{\mathbb{R}_{+}^{n+1}}$,  with the origin chosen to be the anisotropic exocenter $y^*$ and $\widehat{\partial\Sigma}\subset\mathbb{R}^n=\partial\overline{\mathbb{R}^{n+1}_+}$ is star-shaped.  If $H^F_k>0$ on $\Sigma$  for $0\leq k\leq n$, then 
 \begin{align}\label{equ:3.7-capillary}
 	\tilde{R}(\Sigma) \geq \frac{\tilde{I}_{k-1}}{\tilde{I}_k}.
 \end{align}
 Equality holds in \eqref{equ:3.7-capillary} if and only if $\Sigma$ is an  $\omega_0$-capillary Wulff shape.
\end{corollary}
\begin{proof}
	 Here we only verify the anisotropic capillary case, since the closed case follows similarly.
 
 Since $y^*=O$, we have $\max _{\Sigma}\tilde{u}=\tilde{R}$ by Lemma \ref{Lemma:R=maxu} (2). By applying \eqref{equ:3.4-capillary} with $\varphi(\tilde{u})=\tilde{u}^{2 m}$ for $m \geq 1$,
 $$
 \tilde{R}^{2m}\tilde{I}_k=\max_{\Sigma}\tilde{u}^{2 m} \int_{\Sigma}H^F_k d\widetilde{ \mu_F}
 \geq\int_{\Sigma} H^F_k \tilde{u}^{2 m} d\widetilde{ \mu_F} \overset{\eqref{equ:3.4-capillary}}{\geq} \frac{\tilde{I}_{k-1}^{2 m}}{\tilde{I}_k^{2 m-1}},
 $$
  which gives the inequality \eqref{equ:3.7-capillary}.
 If equality holds in \eqref{equ:3.7-capillary}, then 
 $$
 \left(\frac{\tilde{I}_{k-1}}{\tilde{I}_k}\right)^{2 m} \tilde{I}_k\overset{\eqref{equ:3.7-capillary}}{=} \tilde{R}^{2m}\tilde{I}_k\geq \int_{\Sigma} H^F_k \tilde{u}^{2 m} d\widetilde{ \mu_F} \geq \frac{\tilde{I}_{k-1}^{2 m}}{\tilde{I}_k^{2 m-1}}.
 $$ 
 This implies that equality holds in \eqref{equ:3.4-capillary}, then from Theorem \ref{Thm:3.1-capillary}, $\Sigma$ is an $\omega_0$-capillary Wulff shape.
\end{proof}

As a supplement to the lower bound estimate of the anisotropic (capillary) outer radius, we will further investigate the upper bound estimate of the anisotropic (capillary) inner radius. 
\begin{corollary}
	\label{cor:r>}
	 (1) Let $M=\partial \Omega$  be   convex hypersurface for a smooth domain $\Omega \subset \mathbb{R}^{n+1}$, with the anisotropic incenter $A^*=O$. 
	Then  for $0\leq k\leq n$, we have
	\begin{align}\label{equ:3.7'-closed}
		\hat{r}(M) \leq \frac{\hat{I}_{k-1}}{\hat{I}_k}.
	\end{align}
	Equality holds in \eqref{equ:3.7'-closed} if and only if $M$ is a rescaled Wulff shape.
	
	(2) Let $\Sigma $ be a convex  anisotropic $\omega_0$-capillary hypersurface,  for a smooth domain $\widehat{\Sigma}=\Omega \subset \overline{\mathbb{R}_{+}^{n+1}}$,   
    and the anisotropic incenter
    $A^*=O$.  
    Then for $0\leq k\leq n$, we have
	\begin{align}\label{equ:3.7'-capillary}
		\tilde{r}(\Sigma) \leq \frac{\tilde{I}_{k-1}}{\tilde{I}_k}.
	\end{align}
	Equality holds in \eqref{equ:3.7'-capillary} if and only if $\Sigma$ is an  $\omega_0$-capillary Wulff shape.
\end{corollary}
\begin{proof}
	Here we only verify the anisotropic capillary case, since the closed case follows similarly.
	
Since $A^*=O$, we  have 
$ \tilde{r}\widehat{\mathcal{C}}_{\omega_0}\subset\Omega$ and $O\in\mathrm{int}(r\widehat{\partial\mathcal{C}}_{\omega_0}) \subset \mathrm{int}(\widehat{\partial\Sigma})$, then $\tilde{u}>0$. 
For  convex hypersurface $\Sigma$, by \cite{Arxiv-A-F-convex}*{Lemma 3.2 (ii)}, we know $\widetilde{\nu_{{F}}}:\Sigma\to \mathcal{C}_{\omega_0}$ is a diffeomorphism. Then the anisotropic support function can be reparameterized by  $\widetilde{\nu_{{F}}}$ as $\hat{s}(\xi)=\hat{u}\left(\widetilde{\nu_{{F}}}^{-1}(\xi)\right)$ (see \cite{Arxiv-A-F-convex}*{eq. (3.2)}). For any $\xi\in\mathcal{C}_{\omega_0}$, let $t(\xi)$ be the number such that $t(\xi)\xi\in\Sigma$. It follows from the definition of $\tilde{r}(\Sigma)$ that $\tilde{r}\leq \inf_{\xi\in\mathcal{C}_{\omega_0}}t(\xi)$. Then 
\begin{align*}
	\hat{s}(\xi)=&\sup_{y\in\Sigma}G(\mathcal{T}^{-1}(\xi))\(\mathcal{T}^{-1}\xi,y\)\geq G(\mathcal{T}^{-1}(\xi))\(\mathcal{T}^{-1}(\xi),t(\xi)\xi\)
	\\
	=&G(\mathcal{T}^{-1}(\xi))\(\mathcal{T}^{-1}(\xi),t(\xi)\cdot \left(\mathcal{T}^{-1}(\xi)+\omega_0E_{n+1}^F\right)\)
	\\
	=&t(\xi)\(1+\omega_0G(\mathcal{T}^{-1}(\xi))\left(E_{n+1}^F,\mathcal{T}^{-1}(\xi)\right)\),
\end{align*}
which implies that $\tilde{u}\left(\widetilde{ \nu_F}^{-1}(\xi)\right)=\frac{\hat{s}(\xi)}{1+\omega_0G(\mathcal{T}^{-1}(\xi))\left(E_{n+1}^F,\mathcal{T}^{-1}\xi\right)}\geq t(\xi)\geq \tilde{r}(\Sigma)$, for any $\xi\in\mathcal{C}_{\omega_0}$. Since $\Sigma=\widetilde{\nu_{F}}^{-1}\left(\mathcal{C}_{\omega_0}\right)$,  we  know $\tilde{u}(X)\geq \tilde{r}>0$ for any $X\in\Sigma$.

 By applying \eqref{equ:3.5-capillary} with $\varphi(\tilde{u})=\tilde{u}^{m}$ for $0<m < 1$, where $\varphi''(\tilde{u})=m(m-1)\tilde{u}^{m-2}<0$, we have
	$$
	\tilde{r}^{m}\tilde{I}_k\leq \min_{\Sigma}\tilde{u}^{ m} \int_{\Sigma}H^F_k d\widetilde{ \mu_F}
	\leq\int_{\Sigma} H^F_k \tilde{u}^{ m} d\widetilde{ \mu_F} \leq \frac{\tilde{I}_{k-1}^{ m}}{\tilde{I}_k^{ m-1}},
	$$
	which gives the inequality \eqref{equ:3.7'-capillary}.
	If equality holds in \eqref{equ:3.7'-capillary}, then 
	$$
	\left(\frac{\tilde{I}_{k-1}}{\tilde{I}_k}\right)^{ m} \tilde{I}_k=\tilde{r}^{m}\tilde{I}_k\leq \int_{\Sigma} H^F_k \tilde{u}^{ m} d\widetilde{ \mu_F} \leq \frac{\tilde{I}_{k-1}^{ m}}{\tilde{I}_k^{ m-1}}.
	$$ 
	This implies that equality holds in \eqref{equ:3.5-capillary}, then from Theorem \ref{Thm:3.1-capillary}, $\Sigma$ is an $\omega_0$-capillary Wulff shape.
\end{proof}

\begin{remark}
 When $\varphi(x) \equiv 1$, \eqref{equ:3.2-closed} and \eqref{equ:3.2-capillary}  are trivial. When $\varphi(x)=x$, \eqref{equ:3.2-closed} reduces to the anisotropic Minkowski formula \eqref{equ:Minkow},  \eqref{equ:3.2-capillary} reduces to the anisotropic capillary Minkowski formula \eqref{equ:Minkow-capillary}. For $\varphi(x)=x^2$, then \eqref{equ:3.2-closed} becomes 
 \begin{align}
 	\int_{M} H^F_k \hat{u}^2 d \mu_F & =\frac{\left(\int_{M} H^F_{k-1} d \mu_F\right)^2}{\int_{M} H^F_k d \mu_F}+\hat{\delta}_{2, k}\left(\Omega, \frac{\hat{I}_{k-1}}{\hat{I}_k}\cdot \Omega_F\right)^2 
    \label{equ:3.9-close-stability}
 	\\
 	& \geq \frac{\left(\int_{M} H^F_{k-1} d \mu_F\right)^2}{\int_{M} H^F_k d \mu_F}.
 	\label{equ:3.9-closed}
 \end{align}
 We remark that equation \eqref{equ:3.9-close-stability} provides a quantitative description of the stability of inequality \eqref{equ:3.9-closed}. 
 Especially, when $k=1$, this reduces to 
 \begin{align}\label{equ:3.10-closed}
 	\int_{M} H^F_1 \hat{u}^2 d \mu_F=\frac{|M|_F^2}{\int_{M} H^F_1 d \mu_F}+\hat{\delta}_{2,1}\left(\Omega, 
 	\frac{\hat{I}_0}{\hat{I}_1}\cdot \Omega_F\right)^2 \geq \frac{|M|_F^2}{\int_{M} H^F_1 d \mu_F}.
 \end{align} 
 Similar to the Euclidean case, this result can be compared to the inequalities proved in \cite[Theorem 1.6]{Fredeico} and \cite[Theorem 2]{KKK-Miao-2014}, which assert, respectively, for the case where $\W=\mathbb{S}^n$ and  $M$  is a star-shaped mean-convex hypersurface:
 \begin{align}\label{equ:3.11-closed}
 	\int_{M} H^F_1 \hat{\rho}^2 d \mu_F \geq \hat{\omega}_n\left(\frac{|M|_F}{\hat{\omega}_n}\right)^{\frac{n+1}{n}},
 \end{align} 
 and
\begin{align}\label{equ:3.12-closed}
	 \int_{M} H^F_1 \hat{\rho}^2 d \mu_F \geq(n+1)|\Omega|,
\end{align}
 where $\hat{\rho}(X)=F^0(X)$ (if $\W=\mathbb{S}^n$, $\hat{\rho}(X)=|X|$).

 On the one hand, the left-hand side of \eqref{equ:3.10-closed} is not larger than $\int_{M} H^F_1 \hat{\rho}^2 d \mu_F$ for star-shaped case, by \eqref{equ:u<r-closed}. On the other hand, in the star-shaped $F$-mean convex ($H^F_1>0$) case, by the Minkowski type inequality \cite{Xia2017}*{Theorem 1.2}, 
  we have
\begin{align*}
	 \int_{M} H^F_1 d \mu_F \geq \hat{\omega}_n^{\frac{1}{n}}|M|_F^{\frac{n-1}{n}},
\end{align*} 
which implies that the right-hand side of \eqref{equ:3.10-closed} is also not larger than that of \eqref{equ:3.11-closed}. However, it should be noted that our result does not require star-shapedness. Additionally, the RHS of \eqref{equ:3.10-closed} is not smaller than that of \eqref{equ:3.12-closed} in the convex case by another  Alexandrov-Fenchel inequality \eqref{equ:A-F-convex}: 
\begin{align}\label{equ:3.13-closed}
	 |M|_F^2 \geq(n+1)\left(\int_{M} H^F_1 d \mu_F\right)|\Omega|.
\end{align} 
 Therefore, we expect that the inequality $\int_{M} H^F_1 \hat{u}^2 d \mu_F \geq \frac{|M|_F^2}{\int_{M} H^F_1 d \mu_F}$ in \eqref{equ:3.10-closed} is better than \eqref{equ:3.12-closed} in the $F$-mean convex case. However, to the best of our knowledge, the inequality \eqref{equ:3.13-closed} remains unresolved in the $F$-mean-convex setting.
 
 It is also of interest to compare \eqref{equ:3.9-closed} to the following inequality established by Kwong and Miao \cite{KKK-Miao-2015} under the assumptions
 $H^F_k>0 \ (2\leq k\leq n)$ and $\W=\mathbb{S}^n$
 \begin{align}\label{equ:3.14-closed}
 	\int_{M} H^F_k \hat{\rho}^2 d \mu_F \geq \int_{M} H^F_{k-2} d \mu_F.
 \end{align}
 This raises a natural question: does the inequality 
 $$
 \left(\int_{M} H^F_{k-1} d \mu_F\right)^2 \geq \int_{M} H^F_{k-2} d \mu_F \int_{M} H^F_k d \mu_F,
 $$
 hold for anisotropic $k$-convex  hypersurfaces ($H^F_k>0$)? If this is true, then the inequality \eqref{equ:3.9-closed} is stronger than \eqref{equ:3.14-closed}, as the left-hand side of \eqref{equ:3.9-closed} is smaller, while the right-hand side is larger. In the convex case, this inequality indeed holds, by the Alexandrov-Fenchel inequality for convex hypersurfaces (see \eqref{equ:A-F-convex}).
 
 Similarly, for anisotropic capillary hypersurface $\Sigma$, when $\varphi(x)=x^2$, 	\eqref{equ:3.2-capillary} reduces to 
 \begin{align}\label{equ:3.9-capillary-stability} 	
 	\int_{\Sigma} H^F_k \tilde{u}^2 d \widetilde{\mu_F} 
   =&\frac{\left(\int_{\Sigma} H^F_{k-1} d \widetilde{\mu_F}\right)^2}{\int_{\Sigma} H^F_k d \widetilde{\mu_F}}+
   \tilde{\delta}_{2, k}\left(\Omega, \frac{\tilde{I}_{k-1}}{\tilde{I}_k}\cdot \widehat{\mathcal{C}}_{\omega_0}\right)^2 
   \\
    \geq& \frac{\left(\int_{\Sigma} H^F_{k-1} d \widetilde{\mu_F}\right)^2}{\int_{\Sigma} H^F_k d \widetilde{\mu_F}}.\label{equ:3.9-capillary}
 \end{align}
We remark that equation \eqref{equ:3.9-capillary-stability} provides a quantitative description of the stability of inequality \eqref{equ:3.9-capillary}. 
If $\Sigma$ is  convex hypersurface and contain the origin, from \eqref{equ:3.9-capillary} and anisotropic  capillary Alexandrov-Fenchel inequality \cite{Arxiv-A-F-convex}*{Corollary 4.3}, we obtain
 \begin{align}\label{equ:3.12-capillary}
 	\int_{\Sigma} H^F_1 \tilde{\rho}^2 d \widetilde{\mu_F} \geq(n+1)|\Omega|,
 \end{align}
 and 
 \begin{align}\label{equ:3.14-capillary}
 	\int_{\Sigma} H^F_k \tilde{\rho}^2 d \widetilde{\mu_F} \geq \int_{\Sigma} H^F_{k-2} d \widetilde{\mu_F},\quad 2\leq k\leq n.
 \end{align}
If the anisotropic capillary  Alexandrov-Fenchel  inequality \cite{Arxiv-A-F-convex}*{Corollary 4.3} holds for anisotropic $k$-convex hypersurface,  then we know \eqref{equ:3.9-capillary} is stronger than 
\eqref{equ:3.12-capillary}
and \eqref{equ:3.14-capillary}. 
 
 \end{remark}
 
 \section{Sharp upper bounds for the Alexandrov-Fenchel deficit}\label{sec 6}
 This section is devoted to a comparison of the ratios $\frac{I_{k-1}}{I_k}$ and $\frac{I_{k-2}}{I_{k-1}}$, or more generally, to the study of the quantity
 $$\varphi\left(\frac{I_{k-1}}{I_k}\right)-\varphi\left(\frac{I_{k-2}}{I_{k-1}}\right),$$
 for an arbitrary function $\varphi$ (with $I_k$ standing for either $\hat{I}_k$ or $\tilde{I}_k$). Our motivation stems from the anisotropic Alexandrov–Fenchel inequality $\eqref{equ:A-F-convex}$ in $\mathbb{R}^{n+1}$ and its anisotropic capillary version in $\overline{\mathbb{R}^{n+1}_+}$ (see \cite[Corollary 4.3]{Arxiv-A-F-convex}). While the expression we obtain may seem complicated at first glance, its usefulness is demonstrated through appropriate choices of $\varphi$, which lead to a family of clean and geometrically significant inequalities.

\begin{proposition}
	 \label{Prop:4.1}
	  (1) Let $1\leq k\leq n$,  $M$ be a smooth, closed hypersurface in $\mathbb{R}^{n+1}$ with $H^F_k \geq 0$, $H^F_{k-1} \geq 0$, $\hat{I}_{k-1}>0$, and $\hat{I}_{k}>0$. Let $\varphi$ be a $C^2$ function on $\operatorname{Range}(\hat{u})$ and define $\psi(t)=t \varphi(t)$. Then we have 
 \begin{align*}
 	& \hat{I}_{k-1}\left(\varphi\left(\frac{\hat{I}_{k-1}}{\hat{I}_k}\right)-\varphi\left(\frac{\hat{I}_{k-2}}{\hat{I}_{k-1}}\right)\right) \\
 	& +\int_{M}\left(\int_{\frac{I_{k-1}}{I_k}}^{\hat{u}(x)} H^F_k(x) \psi^{\prime \prime}(t)-\int_{\frac{\hat{I}_{k-2}}{\hat{I}_{k-1}}}^{\hat{u}(x)} H^F_{k-1}(x) \varphi^{\prime \prime}(t)\right)(\hat{u}(x)-t) d t d \mu_F \\
 	= & \frac{1}{k\binom{n}{k}} \int_{M} \varphi^{\prime}(\hat{u}) \left\langle \mathrm{d}\nu \circ P_{k-1} \left(\widehat{X^{\top}}\right), \widehat{X^{\top}}\right\rangle  d \mu_g.
 \end{align*}
  (2) Let  $1\leq k\leq n$, $\Sigma$ be a smooth, compact anisotropic $\omega_0$-capillary hypersurface in $\overline{\mathbb{R}^{n+1}_+}$ with $H^F_k \geq 0$, $H^F_{k-1} \geq 0$, $\tilde{I}_{k-1}>0$, and $\tilde{I}_{k}>0$. Let $\varphi$ be a $C^2$ function on $\operatorname{Range}(\tilde{u})$ and define $\psi(t)=t \varphi(t)$. Then we have 
 \begin{align*}
 	& \tilde{I}_{k-1}\left(\varphi\left(\frac{\tilde{I}_{k-1}}{\tilde{I}_k}\right)-\varphi\left(\frac{\tilde{I}_{k-2}}{\tilde{I}_{k-1}}\right)\right) \\
 	& +\int_{\Sigma}\left(\int_{\frac{\tilde{I}_{k-1}}{\tilde{I}_k}}^{\tilde{u}(x)} H^F_k(x) \psi^{\prime \prime}(t)-\int_{\frac{\tilde{I}_{k-2}}{\tilde{I}_{k-1}}}^{\tilde{u}(x)} H^F_{k-1}(x) \varphi^{\prime \prime}(t)\right)(\tilde{u}(x)-t) d t d \widetilde{\mu_F} \\
 	= & \frac{1}{k\binom{n}{k}} \int_{\Sigma} \varphi^{\prime}(\tilde{u}) \cdot\left\langle  \mathrm{d}\nu\circ  P_{k-1} \left(\widetilde{X^{\top}}\right), \widetilde{X^{\top}}\right\rangle  d\mu_g.
 \end{align*}
\end{proposition}

 \begin{proof}
 	We only prove the anisotropic capillary case, while closed setting can be proved similarly.
 	
 We begin by applying the weighted Minkowski formula \eqref{equ:2.4-capillary}, which gives
 \begin{align}
 &	\int_{\Sigma} H^F_{k-1} \varphi(\tilde{u}) d \widetilde{\mu_F}  +\frac{1}{k\binom{n}{k}} \int_{\Sigma} \varphi^{\prime}(\tilde{u}) \left<\mathrm{d}\nu\circ P_{k-1}\left(\widetilde{X^{\top}}\right), \widetilde{X^{\top}}\right> d \mu_g
 	 \nonumber
 	 \\
 	 =&\int_{\Sigma} H^F_k \varphi(\tilde{u}) \tilde{u} d \widetilde{\mu_F}=\int_{\Sigma} \psi(\tilde{u}) H^F_k d \widetilde{\mu_F},
 	\label{equ:4.1-capillary}
 \end{align}
where we use $\nabla(\varphi(\tilde{u}))=\varphi'(\tilde{u})\nabla\tilde{u}=\varphi'(\tilde{u})\frac{\mathrm{d}\nu\left(\widetilde{X^{\top}}\right)}{F(\nu)+\omega_0\<E_{n+1}^F,\nu\>}$ (from \eqref{equ:du=dv(Xi)}). 
 	 
 	 Next, we apply Theorem \ref{Thm:3.1-capillary} to both sides of \eqref{equ:4.1-capillary}. For the right-hand side, we have 	 
 	 \begin{align}
 	 	\mathrm{RHS} &= \tilde{I}_k \psi \left( \frac{\tilde{I}_{k-1}}{\tilde{I}_k} \right) + \int_{\Sigma} \int_{\frac{\tilde{I}_{k-1}}{\tilde{I}_k}}^{\tilde{u}(x)} H^F_k(x) \psi''(t)(\tilde{u}(x) - t) \, dt \, d\widetilde{\mu_F} \notag \\
 	 	&= \tilde{I}_{k-1} \varphi \left( \frac{\tilde{I}_{k-1}}{\tilde{I}_k} \right) + \int_{\Sigma} \int_{\frac{\tilde{I}_{k-1}}{\tilde{I}_k}}^{\tilde{u}(x)} H^F_k(x) \psi''(t)(\tilde{u}(x) - t) \, dt \, d\widetilde{\mu_F}.
 	 \end{align} 	 
 	 
 	 On the other hand, again by applying Theorem \ref{Thm:3.1-capillary}, the first term on the LHS of \eqref{equ:4.1-capillary} becomes 	 
 	 \begin{align}\label{equ:4.3}
 	 	\int_{\Sigma} H^F_{k-1} \varphi(\tilde{u}) \, d\widetilde{\mu_F} = \tilde{I}_{k-1} \varphi \left( \frac{\tilde{I}_{k-2}}{\tilde{I}_{k-1}} \right) + \int_{\Sigma} \int_{\frac{\tilde{I}_{k-2}}{\tilde{I}_{k-1}}}^{\tilde{u}(x)} H^F_{k-1}(x) \varphi''(t)(\tilde{u}(x) - t) \, dt \, d\widetilde{\mu_F}.
 	 \end{align} 	 
 	 Substituting these expressions into \eqref{equ:4.1-capillary} completes the proof.
\end{proof}

For closed  hypersurface $M=\partial\Omega$ or anisotropic $\omega_0$-capillary hypersurface $\Sigma$ with $\Omega=\widehat{\Sigma}$, we will apply Proposition \ref{Prop:4.1} by selecting different functions for $\varphi$. The results we obtain (Theorem \ref{Thm:4.3}, Corollary \ref{Cor:4.4}, and Theorems \ref{Thm:4.5}$\thicksim$\ref{Thm:4.7}), in a conceptual sense, generally take the form:
\begin{align}
	\boxed{\ \text{deficit}+\text{distance}^2=\text{integral}\ }
\end{align}
here the “deficit” refers to the quantity $I_{k-1}^2 - I_k I_{k-2}$ (or equivalently the ratio $\frac{I_{k-1}^2}{I_k I_{k-2}}$) arising from the anisotropic (capillary) Alexandrov–Fenchel inequality. The “distance” quantifies the deviation of $\Omega$ from a rescaled Wulff shape or an $\omega_0$-capillary Wulff shape, while the “integral” denotes a non‑negative integral over $M$ (or $\Sigma$), defined whenever $M$ (or $\Sigma$) satisfies suitable convexity conditions. A key property is that this non‑negative integral vanishes precisely when $M$ is a rescaled Wulff shape (or $\Sigma$ is an $\omega_0$-capillary Wulff shape).

To obtain these estimates, we select an increasing concave function $\varphi$ such that $x\varphi(x)$ is convex (or the reverse when $\varphi$ is decreasing). In particular, we will examine the following choices for $\varphi(x)$:
\begin{enumerate}
	\item $x$;
	\item $\frac{1}{x}$;
	\item $x^m$ for $0 \leq m < 1$;
	\item $x^{-m}$ for $0 \leq m \leq 1$;
	\item $\log x$;
	\item Solution to $\varphi'(x) = \frac{1}{1+x^m}$ for $0 < m \leq 2$. 
\end{enumerate}
Functions (1) and (2) may be viewed as special cases of the families in (3) and (4), respectively. However, we treat them separately since the hypotheses for the corresponding theorems are not identical.

\begin{remark}
	\label{RK:4.2}
	To better summarize and categorize the inequalities/equalities derived for different functional choices of $\varphi$, and in light of the analogous forms between anisotropic closed hypersurface and anisotropic capillary hypersurface geometric quantities, in this section and in Section \ref{sec 7}, we unify the notation for these geometric quantities in both settings. We use $\mathcal{M}$ to denote the closed hypersurface $M=\partial\Omega\subset\mathbb{R}^{n+1}$ or the anisotropic $\omega_0$-capillary hypersurface $\Sigma\subset\overline{\mathbb{R}^{n+1}_+}$ with $\Omega=\widehat{\Sigma}$. We use $\Omega_0$ denote  the Wulff shape $\Omega_F$ or capillary Wulff shape $\widehat{\mathcal{C}}_{\omega_0}$. Let $\omega_n$ denote $\hat{\omega}_n$ or $\tilde{\omega}_n$, $u$ denote $\hat{u}$ or $\tilde{u}$, $X^T$ denote $\widehat{X^{\top}}$ or $\widetilde{X^{\top}}$, $|X|^2$ denote $|X|^2_{G}=G(\nu_F(X))\(X,X\)$ or $|X|^2_{\tilde{G}}=\tilde{G}(\widetilde{\nu_{{F}}})\(X,X\)$, $d\mu$ denote the $d\mu_{{F}}$ or $d\widetilde{\mu_{F}}$, $\delta_{2,k}$ denote $\hat{\delta}_{2,k}$ or $\tilde{\delta}_{2,k}$, $I_k$ denote $\hat{I}_k$ or $\tilde{I}_k$, $R$ denote $\hat{R} $ or $\tilde{R}$ for anisotropic setting or anisotropic capillary setting respectively. 
    We summarize the inequalities and identities from the subsequent theorems and corollaries in Table \ref{table:1}. 
	
	\begin{table}[htbp]
		\centering
		\caption{Summary of inequalities and equations}
		\renewcommand{\arraystretch}{1.7} 
		\setlength{\extrarowheight}{3pt} 
		\newcolumntype{C}[1]{>{\centering\arraybackslash}m{#1}} 
		\begin{tabulary}{1\linewidth}{|L|L|} 
			\hline
			\textbf{Inequality or Equation} & \textbf{Theorem} \\ 
			\hline
			$\frac{I_{k-1}^2 - I_k I_{k-2}}{I_k} + \delta_{2,k} \left( \Omega, \frac{I_{k-1}}{I_k}\cdot \Omega_0    \right)^2 = \frac{1}{k \binom{n}{k}} \int_{\mathcal{M}}  \left\langle \mathrm{d}\nu\circ P_{k-1} \left( X^T\right), X^T\right\rangle   d\mu_g$ & \ref{Thm:4.3} \\ 
			\hline
			$
			\frac{(n+1) I_{n-1}^2-n \omega_n I_{n-2}}{\omega_n}+ n \delta_2\left(\Omega, \frac{I_{n-1}}{\omega_n}\Omega_0\right)^2 \leq \int_{\mathcal{M}} H^F_n|X|^2 d \mu
			$
			&\ref{Cor:4.4}
			\\
			\hline
			$\frac{I_{k-1}^2 - I_k I_{k-2}}{I_{k-2}} + \frac{1}{R^3} \delta_{2,k-1} \left( \Omega, \frac{I_{k-2}}{I_{k-1}}\Omega_0\right)^2 \leq \frac{1}{k \binom{n}{k}} \int_{\mathcal{M}} \frac{\left\langle \mathrm{d}\nu\circ P_{k-1} X^T, X^T\right\rangle }{u^2}d\mu_g$	&\ref{Thm:4.5} (i)
			\\
			\hline
			$I_{k-1} \log \left( \frac{I_{k-1}^2}{I_k I_{k-2}} \right) + \frac{1}{2R} \delta_{2,k} \left( \Omega,  \frac{I_{k-1}}{I_k}\Omega_0 \right)^2 + \frac{1}{2R^2} \delta_{2,k-1} \left( \Omega,\frac{I_{k-2}}{I_{k-1}}\Omega_0 \right)^2 
			\leq \frac{1}{k \binom{n}{k}} \int_{\mathcal{M}} \frac{\left\langle \mathrm{d}\nu\circ P_{k-1} X^T, X^T\right\rangle }{u} d\mu_g$
			&\ref{Thm:4.5} (ii)
			\\
			\hline
			$I_k^{m-1} \cdot \frac{I_{k-1}^2-I_k I_{k-2}}{I_k^m+I_{k-1}^m}+\frac{2+(2-m) (\max_{\mathcal{M}}u)^m}{2\left(1+(\max_{\mathcal{M}}u)^m\right)^2} \delta_{2, k}\left(\Omega, \frac{I_{k-1}}{I_k}\Omega_0\right)^2 
			+\frac{m}{2\left(1+(\max_{\mathcal{M}}u)^m\right)^2 (\max_{\mathcal{M}}u)^{1-m}} \delta_{2, k-1}\left(\Omega, \frac{I_{k-2}}{I_{k-1}}\Omega_0\right)^2 \leq \frac{1}{k\binom{n}{k}} \int_{\mathcal{M}} \frac{\left\langle \mathrm{d}\nu\circ P_{k-1} X^T, X^T\right\rangle }{1+u^m} d \mu_g  $ &\ref{Thm:4.6} (i) ($0< m\leq  1$)
			\\
			\hline
			$I_k^{m-1}  \cdot \frac{I_{k-1}^2-I_k I_{k-2}}{I_k^m+I_{k-1}^m}+\frac{2+(2-m) (\max_{\mathcal{M}}u)^m}{2\left(1+(\max_{\mathcal{M}}u)^m\right)^2} \delta_{2, k}\left(\Omega, \frac{I_{k-1}}{I_k}\Omega_0\right)^2 \leq \frac{1}{k\binom{n}{k}} \int_{\mathcal{M}} \frac{\left\langle \mathrm{d}\nu\circ P_{k-1} X^T, X^T\right\rangle }{1+u^m} d \mu_g$ &\ref{Thm:4.6} (ii) ($1< m\leq 2$)
			\\
			\hline
				$\left(\frac{I_k}{I_{k-1}}\right)^{1-m} \frac{I_{k-1}^2-I_k I_{k-2}}{I_k}+\frac{m+1}{2 (\max_{\mathcal{M}}u)^{1-m}} \delta_{2, k}\left(\Omega, \frac{I_{k-1}}{I_k}\Omega_0\right)^2 \quad+\frac{1-m}{2 (\max_{\mathcal{M}}u)^{2-m}} \delta_{2, k-1}\left(\Omega, \frac{I_{k-2}}{I_{k-1}}\Omega_0\right)^2 \leq \frac{1}{k\binom{n}{k}} \int_{\mathcal{M}} \frac{\left\langle \mathrm{d}\nu\circ P_{k-1} X^T, X^T\right\rangle }{u^{1-m}} d \mu_g$ &\ref{Thm:4.7} (i) ($0\leq  m< 1$)
			\\
			\hline
				$\left(\frac{I_{k}}{I_{k-1}}\right)^{m+1} \frac{I_{k-1}^2-I_k I_{k-2}}{I_{k}}+\frac{1-m}{2 (\max_{\mathcal{M}}u)^{m+1}} \delta_{2, k}\left(\Omega, \frac{I_{k-1}}{I_k}\Omega_0\right)^2 \quad+\frac{m+1}{2 (\max_{\mathcal{M}}u)^{m+2}} \delta_{2, k-1}\left(\Omega, \frac{I_{k-2}}{I_{k-1}}\Omega_0\right)^2 \leq \frac{1}{k\binom{n}{k}} \int_{\mathcal{M}} \frac{\left\langle \mathrm{d}\nu\circ P_{k-1} X^T, X^T\right\rangle }{u^{m+1}} d \mu_g $ &\ref{Thm:4.7} (ii) ($0\leq  m\leq  1$)
			\\
			\hline
				$ \int_{\mathcal{M}} H^F_n|X|^2 d \mu-\frac{n+1}{\omega_n} I_{n-1}^2+n I_{n-2}=(n+1) \delta_2\left(\Omega, \frac{I_{n-1}}{\omega_n}\Omega_0\right)^2 $ &\ref{Thm:5.1}  
			\label{table:1}
			\\\hline
		\end{tabulary}
	\end{table}

\end{remark}

Under the unified notation of Remark \ref{RK:4.2}, we continue to denote by $\mathcal{M}$ either a smooth closed hypersurface $M \subset \mathbb{R}^{n+1}$ (with $M = \partial \Omega$) or a smooth compact anisotropic $\omega_0$-capillary hypersurface $\Sigma \subset \overline{\mathbb{R}^{n+1}_+}$ (with $\Omega = \widehat{\Sigma}$). 
\subsection{Results for anisotropic $k$-convex hypersurfaces}
\begin{theorem}\label{Thm:4.3}
	Let  hypersurface  $\mathcal{M}$ satisfy $H^F_k \geq 0$, $I_k>0$. Then
\begin{align*}
	\frac{I_{k-1}^2 - I_k I_{k-2}}{I_k} + \delta_{2,k} \left( \Omega, \frac{I_{k-1}}{I_k}\cdot \Omega_0    \right)^2 = \frac{1}{k \binom{n}{k}} \int_{\mathcal{M}} \left\langle  \mathrm{d}\nu \circ P_{k-1} \left( X^T\right), X^T \right\rangle  d\mu_g.
\end{align*}
In particular, we have an upper bound for the deficit in the anisotropic (capillary) Alexandrov-Fenchel inequality:
\begin{align}\label{equ:4.4}
	\frac{I_{k-1}^2 - I_k I_{k-2}}{I_k} \leq \frac{1}{k \binom{n}{k}} \int_{\mathcal{M}}\left\langle  \mathrm{d}\nu \circ P_{k-1} \left( X^T\right), X^T \right\rangle  d\mu_g.
\end{align}
If $H^F_k > 0$, then the equality holds if and only if $\mathcal{M}=M$ is a rescaled Wulff shape (or $\mathcal{M}=\Sigma$ is an $\omega_0$-capillary Wulff shape).
\end{theorem}
\begin{proof}
	This follows from Proposition \ref{Prop:4.1} by letting $\varphi(u) = u$. Note that $H^F_{k-1} \geq 0$ and $I_{k-1}>0$ are not needed because when $\varphi(u) = u$, the equation \eqref{equ:4.3} in the proof of Proposition \ref{Prop:4.1} is simply the anisotropic (capillary) Minkowski formula Lemma  \ref{lemma:Minkowski} (or Lemma  \ref{lemma:Minkowski-capillary}), which holds regardless of the sign of $H^F_{k-1}$ and $I_{k-1}$.
	
	If $H^F_k > 0$ and the equality in \eqref{equ:4.4} holds, then
	\begin{align*}
		\int_{\mathcal{M}} (u - \bar{u})^2 H^F_k d\mu = 0, \quad \text{where } \bar{u} = \frac{I_{k-1}}{I_k}.
	\end{align*}
	This implies $(u - \bar{u})^2 \equiv 0$ on $\mathcal{M}=M$ or $\mathcal{M}=\Sigma$, and hence $M=\W_{\bar{u}}(O)$ or $\Sigma=\W_{\bar{u},\omega_0}(E_{n+1}^F)$. 
\end{proof}

A direct consequence of Theorem \ref{Thm:4.3} is a stability result for the geometric inequality \eqref{equ:1.4-closed} (or \eqref{equ:1.4-capillary}), which was established in \cite[Theorem 1.3]{KKK-Wei-2023} under the assumptions that $M$ is a closed convex hypersurface in $\mathbb{R}^{n+1}$ and $\mathcal{W} = \mathbb{S}^n$.

\begin{corollary}\label{Cor:4.4}
	 For convex hypersurface $\mathcal{M}$. We have
$$
n \delta_2\left(\Omega, \frac{I_{n-1}}{\omega_n}\Omega_0\right)^2 \leq \int_{\mathcal{M}} H^F_n|X|^2 d \mu-\frac{(n+1) I_{n-1}^2-n \omega_n I_{n-2}}{\omega_n}.
$$
The equality holds if and only if  $\mathcal{M}=M$ is a rescaled Wulff shape (or $\mathcal{M}=\Sigma$ is an $\omega_0$-capillary Wulff shape).
\end{corollary}

Before proving  Corollary \ref{Cor:4.4}, we need following lemmas:
\begin{lemma}
	\label{lemma:DF^2DF^02}
	For any $0\neq\xi\in\(\mathbb{R}^{n+1},\<\cdot ,\cdot \>,D\)$, we have 
	\begin{align}
		\label{lemma:DF2^-1=DF02}
		\left[\left.D^2\left(\frac{(F^0)^2}{2}\right)\right|_{DF(\xi)}\right]^{-1}=\left.D^2\left(\frac{F^2}{2}\right)\right|_{\xi}.
	\end{align}
	\end{lemma}
\begin{proof}
	From \cite{Ding-Gao-Li-arxiv}*{eq. (3.28)}, for any $i,j=1,\cdots,n+1$, we have
		\begin{align}\label{equ:pf-lemma:DF2^-1=DF02-1}
		D_jF|_{\xi}\cdot D_iF^0|_{DF(\xi)}+F(\xi)D^2_{ik}F^0|_{DF(\xi)}\cdot D^2_{kj}F|_{\xi}=\delta_{ij}.
	\end{align}
	Combining with the $1$-homogeneity of $F$ and $F^{0}$ and \cite{Xia-phd}*{Proposition 1.3}, we can calculate that
	\begin{align*}
		&\sum_{j=1}^{n+1}\left.D^2_{ij}\left(\frac{(F^0)^2}{2}\right)\right|_{DF(\xi)}
		\cdot 
		\left.D^2_{jk}\left(\frac{F^2}{2}\right)\right|_{\xi}
		\\
		=&\sum_{j=1}^{n+1}\(F^0(DF(\xi))D^2_{ij}F^0|_{DF(\xi)}+D_iF^0|_{DF(\xi)}D_jF^0|_{DF(\xi)}\)
		\cdot 
		\(F(\xi)D^2_{jk}F|_{\xi}+D_jF|_{\xi}D_kF|_{\xi} \)
		\\
		=&\sum_{j=1}^{n+1}F(\xi)D^2_{ij}F^0|_{DF(\xi)}D^2_{jk}F|_{\xi}+D_iF^0|_{DF(\xi)}D_jF^0|_{DF(\xi)}F(\xi)D^2_{jk}F|_{\xi}
		\\
		&+D^2_{ij}F^0|_{DF(\xi)}D_jF|_{\xi}D_kF|_{\xi}+D_iF^0|_{DF(\xi)}D_jF^0|_{DF(\xi)}D_jF|_{\xi}D_kF|_{\xi}
		\\
		=&\sum_{j=1}^{n+1}F(\xi)D^2_{ij}F^0|_{DF(\xi)}D^2_{jk}F|_{\xi}+D_iF^0|_{DF(\xi)}D_jF^0|_{DF(\xi)}D_jF|_{\xi}D_kF|_{\xi}
		\\
	=&\sum_{j=1}^{n+1}F(\xi)D^2_{ij}F^0|_{DF(\xi)}D^2_{jk}F|_{\xi}+D_iF^0|_{DF(\xi)}D_kF|_{\xi}
	\\
	\overset{\eqref{equ:pf-lemma:DF2^-1=DF02-1}}{=}&\delta_{ik}.
	\end{align*}
	Similarly, we can check that 
	$$\sum_{j=1}^{n+1}\left.D^2_{ij}\left(\frac{F^2}{2}\right)\right|_{\xi}
	\cdot 
	\left.D^2_{jk}\left(\frac{(F^0)^2}{2}\right)\right|_{DF(\xi)}=\delta_{ik}.$$
	Then we complete the proof. 
\end{proof}
\begin{lemma}
	\label{lemma:AF^-1UV=G}
		For $U,V\in  T_X\mathcal{M}$, we have $\<[A_F(\nu(X))]^{-1}U,V\>=F(\nu)\cdot G(\nu_{{F}}(X))(U,V)$.
\end{lemma}
\begin{proof} 
	   For $X\in\mathcal{M}$, by the proof of \cite{Xia-phd}*{Proposition 1.4}, we know $A_F(\nu)=D^2F(\nu)|_{T_{X}\mathcal{M}}$. 
   We denote $\{e_{i}\}_{i=1}^{n+1}$ as the orthogonal frame on $T_X\mathbb{R}^{n+1}$ with $e_{n+1}=\nu(X)$. 
   From the $1$-homogeneity of $F$, we have $D^2F|_{\nu}\cdot \nu=0$, which implies  $D^2_{e_{i}{e_{n+1}}}F|_{\nu}=0$ for $i=1,\cdots,n+1$. Then for $\alpha,\beta,\gamma=1,\cdots, n$, we have 
   \begin{align}
   	&\sum_{\gamma=1}^{n}\<A_F(\nu)e_{\alpha},e_{\gamma}\>\cdot G(\nu_{{F}})(e_{\gamma},e_{\beta})
   	=\sum_{i=1}^{n+1}D^2_{e_{\alpha}{e_{i}}}F|_{\nu}\cdot G(\nu_{{F}})(e_{i},e_{\beta})\nonumber
   	\\
   	=&
   	\sum_{i=1}^{n+1}D^2_{e_{\alpha}{e_{i}}}F|_{\nu}\cdot \left(D^2_{e_{i}e_{\beta}}F^0|_{\nu_{{F}}}+D_{e_i}F^0|_{\nu_{{F}}}D_{e_{\beta}}F^0|_{\nu_{{F}}}
   	\right)\nonumber
   	\\
   	=&\sum_{i=1}^{n+1}D^2_{e_{\alpha}{e_{i}}}F|_{\nu}\cdot D^2_{e_{i}e_{\beta}}F^0|_{\nu_{{F}}},\label{equ:pf-lemma:AF^-1UV=G-1}
   \end{align}
   where we use the fact that $DF^0(\nu_{{F}})=DF^0(DF(\nu))=\frac{\nu}{F(\nu)}$ (see \cite{Xia-phd}*{Proposition 6.2 (iv)}). We also have $D_{e_{\alpha}}F^0|_{\nu_{{F}}}=\<DF^0|_{\nu_{{F}}},e_{\alpha}\>=\frac{\<\nu,e_{\alpha}\>}{F(\nu)}=0$. 	From \cite{Ding-Gao-Li-arxiv}*{eq. (3.28)}, we have
   \begin{align}\label{equ:pf-lemma:AF^-1UV=G-2}
   \sum_{i=1}^{n+1}D^2_{e_{\alpha}{e_{i}}}F|_{\nu}\cdot D^2_{e_{i}e_{\beta}}F^0|_{\nu_{{F}}}=-\frac{D_{e_{\alpha}}F|_{\nu}\cdot D_{e_{\beta}}F^0|_{\nu_F}}{F(\nu)}+\frac{\delta_{\alpha\beta}}{F(\nu)}=\frac{\delta_{\alpha\beta}}{F(\nu)}.
   \end{align}
   Putting \eqref{equ:pf-lemma:AF^-1UV=G-2} into \eqref{equ:pf-lemma:AF^-1UV=G-1} yields
   \begin{align*}
   	\sum_{\gamma=1}^{n}\<A_F(\nu)e_{\alpha},e_{\gamma}\>\cdot G(\nu_{{F}})(e_{\gamma},e_{\beta})
   	=\frac{\delta_{\alpha\beta}}{F(\nu)}.
   \end{align*}
  Similarly, we can deduce 
  \begin{align*}
  	\sum_{\gamma=1}^{n}G(\nu_{{F}})(e_{\alpha},e_{\gamma})\cdot \<A_F(\nu)e_{\gamma},e_{\beta}\>
  	=\frac{\delta_{\alpha\beta}}{F(\nu)}.
  \end{align*}
  Then we have $$[A_F(\nu)]^{-1}=F(\nu)G(\nu_{{F}})|_{T_X\mathcal{M}},$$ then we complete the proof.
\end{proof}

From \cite{Ding-Gao-Li-arxiv}*{Proposition A.1}, we have following lemma:
\begin{lemma}
	\label{lemma:G-tlide-G}
	Denote $\eta=\omega_0E_{n+1}^{F}$,  $\widetilde{\W}=\W+\eta$, 	
	for any $z\in\W$  and
	$U,V\in T_z\W=T_{\tilde{z}}\widetilde{\W}$, where $\tilde{z}:=\mathcal{T}_{\eta}(z):=z+\eta\in \widetilde{\W}$, we have
	\begin{align*}
		\tilde{G}(\tilde{z})(U,V)=\frac{1}{1+G(z)(z,\eta)}G(z)(U,V),
	\end{align*}
	where $\tilde{G}$ is the anisotropic metric defined by \eqref{equ:G} with respect to new Wulff shape $\widetilde{\W}$.
\end{lemma}

\begin{proof}[\textbf{Proof of Corollary \ref{Cor:4.4}}]
	We just check the case $\mathcal{M}=\Sigma$ as an anisotropic $\omega_0$-capillary convex hypersurface,  while closed convex setting can be proved similarly. 
	
	Since $F(\nu(\xi))$ is the support function of $\xi\in\W$, then $F(\nu(\xi))+\omega_0\<\nu(\xi),E_{n+1}^F\>$ is the support function of $\xi\in \mathcal{C}_{\omega_0}\subset\W+\omega_0E_{n+1}^F$.  Since $\det(\mathrm{d}\widetilde{\nu_{F}})=\det(\mathrm{d}\nu_{F})=H_n^F$, we have 
	\begin{align*}
		\tilde{I}_{n}=&\int_{\Sigma}H_n^Fd\widetilde{\mu_F}=\int_{\widetilde{\nu_{{F}}}^{-1}(\mathcal{C}_{\omega_0})}\det(\mathrm{d}\widetilde{\nu_{F}})\cdot \(F(\nu)+\omega_0\<\nu,E_{n+1}^F\>\)d\mu_g 
		\\
		=&\int_{\mathcal{C}_{\omega_0}}F(\nu)+\omega_0\<\nu,E_{n+1}^F\> d\mu_{\mathcal{C}_{\omega_0}}
		\\
		=&(n+1)\Vol(\widehat{\mathcal{C}}_{\omega_0})=\widetilde{\omega}_n.
	\end{align*}	
	 Since $0=P_n=H_n^FI-P_{n-1}\circ S_F=H_n^FI-S_F\circ P_{n-1}=H_n^FI-A_F(\nu)\circ \mathrm{d}\nu\circ P_{n-1}$, we have $\mathrm{d}\nu\circ  P_{n-1} =H^F_n \cdot A_F^{-1}$. 
Therefore, Theorem \ref{Thm:4.3} and Lemma \ref{lemma:AF^-1UV=G} gives

\begin{align}
	\frac{\tilde{I}_{n-1}^2-\tilde{\omega}_n \tilde{I}_{n-2}}{\tilde{\omega}_n}+\tilde{\delta}_2\left(\Omega, \frac{\tilde{I}_{n-1}}{\tilde{\omega}_n}\cdot \mathcal{C}_{{\omega}_0}\right)^2=\frac{1}{n} \int_{\Sigma} H^F_nG(\nu_{{F}})\left(\widetilde{X^{\top}},\widetilde{X^{\top}}\right) F(\nu) d\mu_g.\label{equ:4.5-capillary}
\end{align}

On the other hand, using the Cauchy-Schwarz inequality and the Minkowski formula, we have
\begin{align}
	\int_{\Sigma} H^F_n\tilde{u}^2 d \widetilde{\mu_F} \geq \frac{1}{\int_{\Sigma} H^F_n d \widetilde{\mu_F}}\left(\int_{\Sigma} H^F_n\tilde{u} d \widetilde{\mu_F}\right)^2=\frac{1}{\tilde{\omega}_n} \tilde{I}_{n-1}^2.
\label{equ:4.6-capillary}
\end{align}
Since \eqref{equ:XT-capillary}, we know $\widetilde{X^{\top}}\in T_X\Sigma$, by Lemma \ref{lemma:G-tlide-G}, we have 
\begin{align}\label{equ:GXT-GXT-tilde}
	\tilde{G}(\widetilde{\nu_{{F}}})(\widetilde{X^{\top}},\widetilde{X^{\top}})
	=\frac{{G}({\nu_{{F}}})(\widetilde{X^{\top}},\widetilde{X^{\top}})}{1+\omega_0G(\nu_{{F}})(\nu_F,E_{n+1}^F)}
	=\frac{F(\nu)\cdot{G}({\nu_{{F}}})(\widetilde{X^{\top}},\widetilde{X^{\top}})}{F(\nu)+\omega_0\<\nu,E_{n+1}^F\>}.
\end{align}
Since $\widetilde{\nu_{{F}}}\in\widetilde{\W}$ is the anisotropic Gauss map of $\widetilde{\W}$ with respect to  new Wulff shape $\widetilde{\W}$, then we also have $\tilde{G}(\widetilde{\nu_{{F}}})\(\widetilde{\nu_{{F}}},\widetilde{\nu_{{F}}}\)=1$, and $\tilde{G}(\widetilde{\nu_{{F}}})\(Y,\widetilde{\nu_{{F}}}\)=0$ for any $Y\in T_X{\Sigma}$. Then from  \begin{align*}
	\widetilde{X^{\top}}=X-\tilde{u}\widetilde{\nu_{{F}}},
\end{align*}
we have
\begin{align}
	\tilde{G}(\widetilde{\nu_{{F}}})\(X,X\)=\tilde{u}
^2+\tilde{G}(\widetilde{\nu_{{F}}})\(\widetilde{X^{\top}},\widetilde{X^{\top}}\).
	\label{equ:X2=u2+T2}
\end{align}

Multiplying \eqref{equ:4.5-capillary} by $n$ and adding  it  to \eqref{equ:4.6-capillary}, by \eqref{equ:GXT-GXT-tilde} and \eqref{equ:X2=u2+T2} we obtain the result.

If the equality holds, then $H^F_n$ is a non-zero multiple of $H^F_n\tilde{u}$, and hence $\tilde{u}$ is constant. Therefore, $\Sigma$ is an $\omega_0$-capillary Wulff shape.
\end{proof}

In Section \ref{sec 7}, we give a new proof of \eqref{equ:1.4-closed} and \eqref{equ:1.4-capillary} based on a different technique: the analysis of the anisotropic (capillary) support function on $\mathcal{W}$ (or $\mathcal{C}_{\omega_0}$).
 This method further yields an explicit interpretation of the deficit in these equalities in terms of the anisotropic (capillary) $L^2$ distance from $\frac{I_{n-1}}{\omega_n}\Omega_0$. See Theorem \ref{Thm:5.1}.

\begin{theorem}
	\label{Thm:4.5}
	For hypersurface $\mathcal{M}$, we suppose the anisotropic exocenter  $y^*=O$, and assume further that $\mathcal{M}$  is star-shaped with respect to $O$. Let $R$ denote the anisotropic (capillary) outer radius of $\mathcal{M}$.
	\begin{enumerate}
		\item[(i)] If $H^F_{k-1} > 0$, then
		\begin{align}
			\frac{I_{k-1}^2 - I_k I_{k-2}}{I_{k-2}} + \frac{1}{R^3} \delta_{2,k-1} \left( \Omega, \frac{I_{k-2}}{I_{k-1}}\Omega_0\right)^2 \leq \frac{1}{k \binom{n}{k}} \int_{\mathcal{M}} \frac{\left\langle \mathrm{d}\nu\circ P_{k-1} X^T, X^T\right\rangle }{u^2}d\mu_g.\label{equ:4.7}
		\end{align}
		The equality holds if and only if $\mathcal{M}=M$ is a rescaled Wulff shape (or $\mathcal{M}=\Sigma$ is an $\omega_0$-capillary Wulff shape).
		
		\item[(ii)] If $H^F_k > 0$, then the Alexandrov-Fenchel ratio $\frac{I_{k-1}^2}{I_k I_{k-2}}$ satisfies
		\begin{align}
			I_{k-1} \log \left( \frac{I_{k-1}^2}{I_k I_{k-2}} \right) + \frac{1}{2R} \delta_{2,k} \left( \Omega,  \frac{I_{k-1}}{I_k}\Omega_0 \right)^2 + \frac{1}{2R^2} \delta_{2,k-1} \left( \Omega,\frac{I_{k-2}}{I_{k-1}}\Omega_0 \right)^2 \nonumber
			\\
			\leq \frac{1}{k \binom{n}{k}} \int_{\mathcal{M}} \frac{\left\langle \mathrm{d}\nu\circ P_{k-1} X^T, X^T\right\rangle }{u} d\mu_g.\label{equ:4.8}
		\end{align}
		The equality holds if and only if $\mathcal{M}=M$ is a rescaled Wulff shape (or $\mathcal{M}=\Sigma$ is an $\omega_0$-capillary Wulff shape).
	\end{enumerate}
\end{theorem}
\begin{proof}
	\textbf{Proof of (i).} 
	Since $H^F_{k-1} > 0$ on $\mathcal{M}$, we have that $H^F_{k-2}>0$. So both $I_{k-1}$ and $I_{k-2}$ are positive. Let $\varphi(u) = \frac{1}{u}$, then by the proof of Proposition \ref{Prop:4.1} we have
	$$
	\begin{aligned}
		& -\frac{1}{k\binom{n}{k}} \int_{\mathcal{M}} \frac{\left\langle \mathrm{d}\nu\circ P_{k-1} X^T, X^T\right\rangle }{u^2} d \mu_g \\
		= & I_{k-1}\left(\frac{I_k}{I_{k-1}}-\frac{I_{k-1}}{I_{k-2}}\right)-\int_{\mathcal{M}} \int_{\frac{I_{k-2}}{I_{k-1}}}^{u(x)} H^F_{k-1} \varphi^{\prime \prime}(t)(u(x)-t) d t d \mu \\
		\leq & I_{k-1}\left(\frac{I_k}{I_{k-1}}-\frac{I_{k-1}}{I_{k-2}}\right)-\frac{1}{2} (\min _I \varphi^{\prime \prime} )\cdot \int_{\mathcal{M}} H^F_{k-1}(u-\bar{u})^2 d \mu \\
		= & \frac{I_k I_{k-2}-I_{k-1}{ }^2}{I_{k-2}}-\frac{1}{2}\left(\min _I \varphi^{\prime \prime}\right)\cdot  \delta_{2, k-1}\left(\Omega, \bar{u}\Omega_0\right)^2,
	\end{aligned}
	$$	
	where	
	$$
	\bar{u}=\frac{\int_{\mathcal{M}} H^F_{k-1} u d \mu}{\int_{\mathcal{M}} H^F_{k-1} d \mu}=\frac{I_{k-2}}{I_{k-1}}.
	$$		
	Besides, we have	
	$$
	\min _I \varphi^{\prime \prime}=\frac{2}{\max _{\mathcal{M}} u^3}=\frac{2}{R^3}.
	$$	
	Then, rearranging gives	
	$$
	\frac{I_{k-1}^2-I_k I_{k-2}}{I_{k-2}}+\frac{1}{R^3} \delta_{2, k-1}\left(\Omega, \frac{I_{k-2}}{I_{k-1}}\Omega_0\right)^2 \leq \frac{1}{k\binom{n}{k}} \int_{\mathcal{M}} \frac{\left\langle \mathrm{d}\nu\circ P_{k-1} X^T, X^T\right\rangle }{u^2}d\mu_g.
	$$
		
	We now analyze the case of equality. First, by Taylor's theorem,	
	\begin{align}\label{equ:4.9}
		\varphi(u(x))-\varphi(\bar{u}) \geq \varphi^{\prime}(\bar{u})(u(x)-\bar{u})+\frac{1}{2} \min _I \varphi^{\prime \prime}\cdot (u(x)-\bar{u})^2,
	\end{align}
	holds for all $x \in \mathcal{M}$. Note that $\varphi^{\prime \prime}$ is strictly decreasing. If $u \not \equiv \bar{u}$, then $\min _I \varphi^{\prime \prime}<\varphi^{\prime \prime}(\bar{u})$, and there exists an open set $U \subset \mathcal{M}$ such that $|u(x)-\bar{u}|<\left|\bar{u}-u\left(x_0\right)\right|$ for $x \in U$, where $\varphi^{\prime \prime}\left(u\left(x_0\right)\right)=\min _I \varphi^{\prime \prime}$. By Taylor's theorem, for $x \in U$, we have $\varphi(u(x))-\varphi(\bar{u})>$ $\varphi^{\prime}(\bar{u})(u(x)-\bar{u})+\frac{1}{2} \min _I \varphi^{\prime \prime}\cdot (u(x)-\bar{u})^2$. Integrating \eqref{equ:4.9} with respect to the measure $H^F_{k-1} d \mu$ thus gives a strict Jensen inequality. In view of the proof of Proposition \ref{Prop:4.1}, the equality in \eqref{equ:4.7} cannot hold.

Therefore, the equality in \eqref{equ:4.7} holds if and only if $u \equiv \bar{u}$, which implies $\mathcal{M}=M$ is a rescaled Wulff shape (or $\mathcal{M}=\Sigma$ is an $\omega_0$-capillary Wulff shape).

\textbf{Proof of (ii).} Since $H^F_{k} > 0$ on $\mathcal{M}$, we have that $H^F_{k-2}>0$ and $H^F_{k-1}>0$. So we have $I_k>0,I_{k-1}>0$ and $I_{k-2}>0$. Take $\varphi(u)=\log u$ in Proposition \ref{Prop:4.1}. Since $\min _I \psi^{\prime \prime}=\frac{1}{R}$ and $\max _I \varphi^{\prime \prime}=-\frac{1}{R^2}$, we have
$$
\begin{aligned}
	& I_{k-1}\left(\log \left(\frac{I_{k-1}}{I_k}\right)-\log \left(\frac{I_{k-2}}{I_{k-1}}\right)\right)+\frac{1}{2 R} \delta_{2, k}\left(\Omega, \frac{I_{k-1}}{I_k}\Omega_0\right)^2 \\
	& \quad+\frac{1}{2 R^2} \delta_{2, k-1}\left(\Omega, \frac{I_{k-2}}{I_{k-1}}\Omega_0\right)^2 \leq \frac{1}{k\binom{n}{k}} \int_{\mathcal{M}} \frac{\left\langle \mathrm{d}\nu\circ P_{k-1} X^T, X^T\right\rangle }{u} d \mu_g .
\end{aligned}
$$
Rearranging, we obtain the desired result.

As $\varphi^{\prime \prime}$ is strictly increasing, if the equality case holds, the equality case follows from the same type of argument as in Case (i). 
\end{proof}

\subsection{Results for convex hypersurfaces.}
 \begin{theorem}\label{Thm:4.6}
 	For  convex hypersurface $\mathcal{M}$, we suppose the origin  $O$  cannot lie strictly outside the region enclosed by the closed hypersurface $M$ (or  the domain $\widehat{\partial\Sigma}\subset\mathbb{R}^n$ for $\mathcal{M}=\Sigma$ case). Let $r$ denote $\max_{\mathcal{M}}u$ here. Then
 	
(i). For $0<m \leq 1$,
\begin{align}
	I_k^{m-1} & \cdot \frac{I_{k-1}^2-I_k I_{k-2}}{I_k^m+I_{k-1}^m}+\frac{2+(2-m) r^m}{2\left(1+r^m\right)^2} \delta_{2, k}\left(\Omega, \frac{I_{k-1}}{I_k}\Omega_0\right)^2 
	\nonumber
	\\
	& +\frac{m}{2\left(1+r^m\right)^2 r^{1-m}} \delta_{2, k-1}\left(\Omega, \frac{I_{k-2}}{I_{k-1}}\Omega_0\right)^2 \leq \frac{1}{k\binom{n}{k}} \int_{\mathcal{M}} \frac{\left\langle \mathrm{d}\nu\circ P_{k-1} X^T, X^T\right\rangle }{1+u^m} d \mu_g . \label{equ:4.10}
\end{align}

(ii). For $1<m \leq 2$,
\begin{align}
	I_k^{m-1} & \cdot \frac{I_{k-1}^2-I_k I_{k-2}}{I_k^m+I_{k-1}^m}+\frac{2+(2-m) r^m}{2\left(1+r^m\right)^2} \delta_{2, k}\left(\Omega, \frac{I_{k-1}}{I_k}\Omega_0\right)^2 \nonumber
	\\
	& \leq \frac{1}{k\binom{n}{k}} \int_{\mathcal{M}} \frac{\left\langle \mathrm{d}\nu\circ P_{k-1} X^T, X^T\right\rangle }{1+u^m} d \mu_g.\label{equ:4.11}
\end{align}
If $H^F_k>0$, then the equality holds in \eqref{equ:4.10} or \eqref{equ:4.11} if and only if $\mathcal{M}=M$ is a rescaled Wulff shape (or $\mathcal{M}=\Sigma$ is an $\omega_0$-capillary Wulff shape).
 \end{theorem}
\begin{proof}	
Since the origin  $O$  cannot lie strictly outside the region enclosed by the closed hypersurface $M$ (or  the domain $\widehat{\partial\Sigma}\subset\mathbb{R}^n$ for $\mathcal{M}=\Sigma$ case), we know $u \geq 0$ and $\max_{\mathcal{M}}u>0$. 
 
 Let $\varphi$ be the function satisfying $\varphi^{\prime}(u)=\frac{1}{1+u^m}$ with $\varphi(0)=0$. Define $\psi(u)=u \varphi(u)$. We can compute that 
 $$
 \varphi^{\prime \prime}(u)=-\frac{m u^{m-1}}{\left(1+u^m\right)^2} \quad \text { and } \quad \psi^{\prime \prime}(u)=2 \varphi^{\prime}(u)+u \varphi^{\prime \prime}(u)=\frac{2+(2-m) u^m}{\left(1+u^m\right)^2}.
 $$ 
 Then we have 
 $$
 \min _I \psi^{\prime \prime}=\frac{2+(2-m)\left(\max _{\mathcal{M}} u\right)^m}{\left(1+\left(\max _{\mathcal{M}} u\right)^m\right)^2}=\frac{2+(2-m) r^m}{\left(1+r^m\right)^2} .
 $$ 
We analyze the maximum of $\varphi^{\prime \prime}$ :
\begin{itemize}
	\item[(1)] For $0<m \leq 1$, 
 $$
 \max _I \varphi^{\prime \prime}=-\frac{m}{\left(1+\left(\max _{\mathcal{M}} u\right)^m\right)^2\left(\max _{\mathcal{M}} u\right)^{1-m}}=-\frac{m}{\left(1+r^m\right)^2 r^{1-m}}.
 $$ 
 \item[(2)] For $1<m \leq 2, \max _I \varphi^{\prime \prime} \leq 0$.
\end{itemize}
 
In the case where $0<m \leq 1$, by Proposition \ref{Prop:4.1}, we derive the following inequality : 
 \begin{align}
 	& \quad \frac{1}{k\binom{n}{k}} \int_{\mathcal{M}} \frac{\left\langle \mathrm{d}\nu\circ P_{k-1} X^T, X^T\right\rangle }{1+u^m} d \mu_g 
 	\nonumber
 	\\
 	& \geq I_{k-1}\left(\varphi\left(\frac{I_{k-1}}{I_k}\right)-\varphi\left(\frac{I_{k-2}}{I_{k-1}}\right)\right) \nonumber
 	\\
 	& \quad+\frac{1}{2} \min _I \psi^{\prime \prime} \int_{\mathcal{M}} H^F_k\left(u-\frac{I_{k-1}}{I_k}\right)^2 d \mu-\frac{1}{2} \max _I \varphi^{\prime \prime} \int_{\mathcal{M}} H^F_{k-1}\left(u-\frac{I_{k-2}}{I_{k-1}}\right)^2 d \mu\nonumber
 	\\
 	& =I_{k-1}\left(\varphi\left(\frac{I_{k-1}}{I_k}\right)-\varphi\left(\frac{I_{k-2}}{I_{k-1}}\right)\right) \nonumber
 	\\
 	& \quad+\frac{2+(2-m) r^m}{2\left(1+r^m\right)^2} \delta_{2, k}\left(\Omega, \frac{I_{k-1}}{I_k}\Omega_0\right)^2 \nonumber
 	\\
 	& \quad+\frac{m}{2\left(1+r^m\right)^2 r^{1-m}} \delta_{2, k-1}\left(\Omega, \frac{I_{k-2}}{I_{k-1}}\Omega_0\right)^2.\label{equ:4.12}
 \end{align}

 In the case where $1<m \leq 2$, similarly, we have instead 
 \begin{align}
 	& \frac{1}{k\binom{n}{k}} \int_{\mathcal{M}} \frac{\left\langle \mathrm{d}\nu\circ P_{k-1} X^T, X^T\right\rangle }{1+u^m} d \mu_g \nonumber
 	\\
 	\geq & I_{k-1}\left(\varphi\left(\frac{I_{k-1}}{I_k}\right)-\varphi\left(\frac{I_{k-2}}{I_{k-1}}\right)\right) \nonumber
 	\\
 	& \quad+\frac{2+(2-m) r^m}{2\left(1+r^m\right)^2} \delta_{2, k}\left(\Omega, \frac{I_{k-1}}{I_k}\Omega_0\right)^2.\label{equ:4.13}
 \end{align} 
 
 Let $u_2=\frac{I_{k-1}}{I_k}$ and $u_1=\frac{I_{k-2}}{I_{k-1}}$. Note that $u_2 \geq u_1$ by the classical Alexandrov-Fenchel inequality \eqref{equ:A-F-convex} in $\mathbb{R}^{n+1}$ and Alexandrov-Fenchel inequality for anisotropic capillary convex bodies in $\overline{\mathbb{R}^{n+1}_+}$ (see \cite{Arxiv-A-F-convex}*{Corollary 4.3}). Then by mean value theorem, 
 $$
 \varphi\left(u_2\right)-\varphi\left(u_1\right)=\frac{1}{1+c^m}\left(u_2-u_1\right) \geq \frac{1}{1+u_2^m}\left(u_2-u_1\right),
 $$
 for some $c \in\left[u_1, u_2\right]$. Putting this into the inequalities \eqref{equ:4.12} and \eqref{equ:4.13} above, we can get the result.
 
 If $H^F_k>0$ and the equality case holds, then, as in the proof of Theorem \ref{Thm:4.5}, the injectivity of $\psi^{\prime \prime}(u)=\frac{2+(2-m) u^m}{\left(1+u^m\right)^2}$ implies that $u=\bar{u}$ is a constant. Therefore, $\mathcal{M}=M$ is a rescaled Wulff shape (or $\mathcal{M}=\Sigma$ is an $\omega_0$-capillary Wulff shape).
\end{proof}

\begin{theorem}\label{Thm:4.7}
	For  convex hypersurface $\mathcal{M}$, we suppose the origin  $O$  cannot lie strictly outside the region enclosed by the closed hypersurface $M$ (or  the domain $\widehat{\partial\Sigma}\subset\mathbb{R}^n$ for $\mathcal{M}=\Sigma$ case). Let $r$ denote $\max_{\mathcal{M}}u$ here. Then
	
(i). For $0 \leq m<1$,
\begin{align}
	& \left(\frac{I_k}{I_{k-1}}\right)^{1-m} \frac{I_{k-1}^2-I_k I_{k-2}}{I_k}+\frac{m+1}{2 r^{1-m}} \delta_{2, k}\left(\Omega, \frac{I_{k-1}}{I_k}\Omega_0\right)^2 \nonumber
	\\
	& \quad+\frac{1-m}{2 r^{2-m}} \delta_{2, k-1}\left(\Omega, \frac{I_{k-2}}{I_{k-1}}\Omega_0\right)^2 \leq \frac{1}{k\binom{n}{k}} \int_{\mathcal{M}} \frac{\left\langle \mathrm{d}\nu\circ P_{k-1} X^T, X^T\right\rangle }{u^{1-m}} d \mu_g .\label{equ:4.14}
\end{align}
The equality holds if and only if $\mathcal{M}=M$ is a rescaled Wulff shape (or $\mathcal{M}=\Sigma$ is an $\omega_0$-capillary Wulff shape).

(ii). For $0 \leq m \leq 1$,
\begin{align}
	& \left(\frac{I_{k}}{I_{k-1}}\right)^{m+1} \frac{I_{k-1}^2-I_k I_{k-2}}{I_{k}}+\frac{1-m}{2 r^{m+1}} \delta_{2, k}\left(\Omega, \frac{I_{k-1}}{I_k}\Omega_0\right)^2 \nonumber
	\\
	& \quad+\frac{m+1}{2 r^{m+2}} \delta_{2, k-1}\left(\Omega, \frac{I_{k-2}}{I_{k-1}}\Omega_0\right)^2 \leq \frac{1}{k\binom{n}{k}} \int_{\mathcal{M}} \frac{\left\langle \mathrm{d}\nu\circ P_{k-1} X^T, X^T\right\rangle }{u^{m+1}} d \mu_g .\label{equ:4.15}
\end{align}
The equality holds if and only if $\mathcal{M}=M$ is a rescaled Wulff shape (or $\mathcal{M}=\Sigma$ is an $\omega_0$-capillary Wulff shape).
\end{theorem}
\begin{proof}
 Since the origin  $O$  cannot lie strictly outside the region enclosed by the closed hypersurface $M$ (or  the domain $\widehat{\partial\Sigma}\subset\mathbb{R}^n$ for $\mathcal{M}=\Sigma$ case), we know $u \geq 0$ and $\max_{\mathcal{M}}u>0$. 
 
\textbf{Proof of (i).} Assume first $m>0$. Let $\varphi(u)=u^m$ in Proposition \ref{Prop:4.1}. Note that $\psi(u)=u \varphi(u)=u^{m+1}$ is convex, but $u^m$ is concave on $\{u>0\}$. It follows that
$$
\min _I \psi^{\prime \prime}=\frac{m(m+1)}{(\max u)^{1-m}}=\frac{m(m+1)}{r^{1-m}} \geq 0,
$$
and
$$
\max _I \varphi^{\prime \prime}=\frac{m(m-1)}{r^{2-m}} \leq 0 .
$$
Combining with Proposition \ref{Prop:4.1} yields: 
$$
\begin{aligned}
	& \quad I_{k-1}\left(\left(\frac{I_{k-1}}{I_k}\right)^m-\left(\frac{I_{k-2}}{I_{k-1}}\right)^m\right)+\frac{m(m+1)}{2 r^{1-m}} \delta_{2, k}\left(\Omega, \frac{I_{k-1}}{I_k}\Omega_0\right)^2 \\
	& \quad+\frac{m(1-m)}{2 r^{2-m}} \delta_{2, k-1}\left(\Omega, \frac{I_{k-2}}{I_{k-1}}\Omega_0\right)^2 \\
	& \leq \frac{m}{k\binom{n}{k}} \int_{\mathcal{M}} \frac{\left\langle \mathrm{d}\nu\circ P_{k-1} X^T, X^T\right\rangle }{u^{1-m}} d \mu_g .
\end{aligned}
$$
	
	Define $u_2 = \frac{I_{k-1}}{I_k}$ and $u_1 = \frac{I_{k-2}}{I_{k-1}}$. From the anisotropic Alexandrov–Fenchel inequality \eqref{equ:A-F-convex} (in $\mathbb{R}^{n+1}$) and its extension to anisotropic capillary convex bodies \cite[Corollary 4.3]{Arxiv-A-F-convex}, we have $u_2 \ge u_1$. The mean value theorem then gives a number $c \in [u_1, u_2]$ such that
	$$
	u_2^m-u_1^m=\frac{m}{c^{1-m}}\left(u_2-u_1\right) \geq \frac{m}{\left(\frac{I_{k-1}}{I_k}\right)^{1-m}}\left(u_2-u_1\right),
	$$	
    Substituting this into the above inequality and dividing by $m$ yields the result.
	
	If $m=0$, we can get the inequality by letting $m \downarrow 0$ in \eqref{equ:4.14}.
	
	For $0<m<1$, since $\varphi^{\prime \prime}$ is injective, the equality case follows by an argument analogous to that in Theorem  \ref{Thm:4.5}. (If $m=1$,  the expression becomes an identity, as shown in Theorem \ref{Thm:4.3}.)
	
	If $m=0$ and the equality holds, then	we have
	$$
	\begin{aligned}
		\frac{I_{k-1}^2-I_k I_{k-2}}{I_{k-1}}+\frac{1}{2 r} \delta_{2, k}\left(\Omega, \frac{I_{k-1}}{I_k}\Omega_0\right)^2 & +\frac{1}{2 r^2} \delta_{2, k-1}\left(\Omega, \frac{I_{k-2}}{I_{k-1}}\Omega_0\right)^2 \\
		& =\frac{1}{k\binom{n}{k}} \int_{\mathcal{M}} \frac{\left\langle \mathrm{d}\nu\circ P_{k-1} X^T, X^T\right\rangle }{u} d \mu_g.
	\end{aligned}
	$$		
	On the other hand, comparing with \eqref{equ:4.8} and $R\geq \max_{\mathcal{M}}u$, it suffices to show that	
	$$
	I_{k-1} \log \left(\frac{I_{k-1}^2}{I_k I_{k-2}}\right) \geq \frac{I_{k-1}^2-I_k I_{k-2}}{I_{k-1}},
	$$	
	as equality in \eqref{equ:4.8} then implies that  $\mathcal{M}=M$ is a rescaled Wulff shape (or $\mathcal{M}=\Sigma$ is an $\omega_0$-capillary Wulff shape). 
	Let $x=$ $\frac{I_{k-1}^2}{I_k I_{k-2}}-1$. Then $x \geq 0$ by the Alexandrov-Fenchel inequality, and it suffices to prove the following inequality, which is a basic result in calculus.
	$$
	\log (1+x) \geq \frac{x}{1+x}, \quad x \geq 0.
	$$
	
	\textbf{Proof of (ii).} Let $\varphi(u) = u^{-m}$ and assume first that $m > 0$. Following the same approach used in the proof of \eqref{equ:4.14}, we obtain
	$$
	\begin{aligned}
		& \frac{m}{k\binom{n}{k}} \int_{\mathcal{M}} \frac{\left\langle \mathrm{d}\nu\circ P_{k-1} X^T, X^T\right\rangle }{u^{m+1}} d \mu_g \\
		\geq & m\left(\frac{I_{k}}{I_{k-1}}\right)^{m+1} \frac{I_{k-1}^2-I_k I_{k-2}}{I_{k}}+\frac{m(1-m)}{2 r^{m+1}} \delta_{2, k}\left(\Omega, \frac{I_{k-1}}{I_k}\Omega_0\right)^2 \\
		& +\frac{m(m+1)}{2 r^{m+2}} \delta_{2, k-1}\left(\Omega, \frac{I_{k-2}}{I_{k-1}} \Omega_0\right)^2 .
	\end{aligned}
	$$	
	Dividing this inequality by $m$, we can get the result. If we let $m \downarrow 0$, we can obtain the result for $m=0$.
	
	For $0 < m \le 1$, since $\varphi''$ is injective, the equality case can be established by an argument similar to that used in Theorem \ref{Thm:4.5}. The situation $m = 0$ is covered by the equality case of \eqref{equ:4.14}, which already gives the desired conclusion for $m = 0$.
	
\end{proof}

\section{Stability of a weighted geometric inequality}\label{sec 7}


In Corollary \ref{Cor:4.4}, we derive that for convex hypersurface $\mathcal{M}$,  the following inequality holds:
\begin{align}
	\frac{n+1}{\omega_n} I_{n-1}^2-n I_{n-2} \leq \int_{\mathcal{M}} H^F_n|X|^2 d \mu.
\label{equ:5.1}
\end{align}
The equality holds if and only if  $\mathcal{M}=M$ is a rescaled Wulff shape (or $\mathcal{M}=\Sigma$ is an $\omega_0$-capillary Wulff shape).

For $\W=\mathbb{S}^n$ and $\mathcal{M}=M$ as closed convex hypersurface case,  inequality \eqref{equ:5.1} is the $k=n$ case of \cite{KKK-Wei-2023}*{Theorem 1.3}. And  it  can be derived using multiple approaches.  It was first proved in \cite{KKK-Wei-Wheeler-W} (when $n=2$), can also be derived using the inverse curvature flow \cite{KKK-Wei-2023}. In \cite{kwong-Wei-deficit}*{Corollary 4.4}, Kwong and Wei use the  weighted Minkowski formula derived this inequality. Furthermore, in \cite{kwong-Wei-deficit}*{Theorem  5.1}, they consider the deficit of this inequality, and   used a third approach based on the analysis of the support function on the sphere, which, in fact, provided the most precise result.

For anisotropic setting and anisotropic capillary setting, we also consider stability of $\eqref{equ:5.1}$. Specifically, if the deficit
$$
\int_{\mathcal{M}} H^F_n|X|^2 d \mu-\frac{n+1}{\omega_n} I_{n-1}^2+n I_{n-2}
$$
is small, to what extent does the hypersurface $\mathcal{M}$ approximate a rescaled Wulff shape (or anisotropic $\omega_0$-capillary Wulff shape)?  

Inspired by \cite{kwong-Wei-deficit}, we shall derive an exact formula for its deficit. In particular, we will show that the deficit of this inequality corresponds to the square of the anisotropic (capillary) $L^2$ distance between $\Omega$ and $\bar{u}\Omega_0$ with $\bar{u}=\frac{I_{n-1}}{\omega_n}$.

\begin{theorem}\label{Thm:5.1}
	 For a  convex hypersurface $\mathcal{M}$, we have
$$
\int_{\mathcal{M}} H^F_n|X|^2 d \mu-\frac{n+1}{\omega_n} I_{n-1}^2+n I_{n-2}=(n+1) \delta_2\left(\Omega, \bar{u}\Omega_0\right)^2.
$$
Here $\bar{u}=\frac{I_{n-1}}{\omega_n}$. 
\end{theorem}
\begin{proof}
	Here we only verify the anisotropic capillary case ($\mathcal{M}=\Sigma$), since the closed case follows similarly.
	
	For new Wulff shape $\widetilde{\W}=\W+\omega_0E_{n+1}^F$ with Minkowski norm $\tilde{F}(z)=F(z)+\omega_0\<z,E_{n+1}^F\>$ (see \cite{Ding-Gao-Li-arxiv}*{Section 5.2}) and dual Minkowski norm $\tilde{F}^0$, we use $$\tilde{g}(\xi)=\tilde{G}(\xi)|_{T_{\xi}\mathcal{C}_{\omega_0}}=\left.\left(\frac{D^2(\tilde{F}^0)^2}{2}(\xi)\right)\right|_{T_{\xi}\mathcal{C}_{\omega_0}}$$
	 denote the new anisotropic metric of $\mathcal{C}_{\omega_0}\subset\widetilde{\W}$ with respect to new Wulff shape $\widetilde{\W}$. $\tilde{Q}$ (see eq. \eqref{equ:Q}) denote the $(0,3)$-tensor given by $\tilde{F}^0$. 

 Let $\tilde{\nabla},\tilde{\Delta }$, and $d \mu_{\tilde{g}}$ be the gradient, the Laplacian, and the area measure with respect to the  metric $\tilde{g}$.  
 From \cite{Xia13}*{Lemma 2.8}, for hypersurface $(\Sigma,g)$, if we assume $\tilde{F}d\mu_g=\tilde{\varphi}d\mu_{\tilde{g}}$, then $\partial_i\log\tilde{\varphi}=\tilde{g}^{jk}(\widetilde{\nu_{{F}}})\tilde{A}_{ijk}$, where $\tilde{A}$ is the $(0,3)$-tensor \eqref{AA} with respect to new Wulff shape $\widetilde{\W}$, and if $\Sigma=\mathcal{C}_{\omega_0}$, $\tilde{A}_{ijk}=-\frac{1}{2}\tilde{Q}_{ijk}$ since anisotropic Gauss map of $\xi\in\mathcal{C}_{\omega_0}$ (with respect to $\widetilde{\W}$) is $\widetilde{\nu_{F}}(\xi)=\xi$. 
 
For an anisotropic $\omega_0$-capillary convex hypersurface $\Sigma$, it is known that the Gauss map $\widetilde{\nu_F}: \Sigma \to \mathcal{C}_{\omega_0}$ is a diffeomorphism (see \cite[Lemma 3.2]{Arxiv-A-F-convex}). Consequently, the position vector $X$ and the anisotropic capillary support function $\tilde{u}$ of $\Sigma$ can be reparametrized via $\widetilde{\nu_F}^{-1}$ as functions on $\mathcal{C}_{\omega_0}$; by a slight abuse of notation, we still denote these reparametrized quantities by $X$ and $\tilde{u}$. From $\eqref{equ:XT-capillary}$, we have $\tilde{u}(\xi) = \tilde{G}(\xi)(X, \xi)$ for $\xi = \widetilde{\nu_F}(X(\xi)) \in \mathcal{C}_{\omega_0} \subset \widetilde{\mathcal{W}}$.
Given an orthonormal frame $\{e_i(\xi)\}_{i=1}^n$ on $T_\xi \mathcal{C}_{\omega_0}$, and we rotate the coordinates so that $\tilde{g}(e_n(\xi),Y)=0$ for any $Y\in T_{\xi}(\partial\mathcal{C}_{\omega_0})$ on $\partial\mathcal{C}_{\omega_0}$, from \cite{Ding-Gao-Li-arxiv}*{Lemma 5.10}, we know $\tilde{g}(\tilde{\nabla}\tilde{u},e_n)=0$ for $\xi\in\partial\mathcal{C}_{\omega_0}$. We obtain
 \begin{align*}
 	\tilde{\nabla}_{e_i}\tilde{u}=&\tilde{\nabla}_{e_i}\tilde{G}(\xi)\(X,\xi\) 	
 	\\
 	=&\tilde{G}(\xi)\(D_{e_i}X,\xi\)+\tilde{G}(\xi)\(X,D_{e_i}\xi\)+\tilde{Q}(\xi)\(X,\xi,D_{e_i}\xi\)	
 	\\
 	=&\tilde{G}(\xi)\(e_i,X\),
 \end{align*} 
 where we use $\tilde{G}(\xi)(\xi,D_{e_i}X)=0$ (since $D_{e_i}X\in T_X\Sigma=T_{\xi}\mathcal{C}_{\omega_0}$) and $\tilde{Q}(\xi)(\xi,\cdot,\cdot)=0$. Then we have  
 $$X=\tilde{u}(\xi) \xi+\tilde{\nabla} \tilde{u}(\xi), \quad\xi \in \mathcal{C}_{\omega_0}.$$  
So $|X|_{\tilde{G}}^2=\tilde{u}^2+|\tilde{\nabla} \tilde{u}|_{\tilde{G}}^2$. Since $\det(d\widetilde{\nu_{{F}}})=\det(d\nu_{{F}})=H_n^F$, we also have the following  formula: 
\begin{align}\label{equ:H^F_ndu=ds}
	H^F_n d \widetilde{\mu_F}=\tilde{F}\det(\mathrm{d}\widetilde{\nu_{F}}) d\mu_{g({\Sigma})}=\tilde{F}d\mu_{{\mathcal{C}_{\omega_0}}}=\tilde{\varphi} d\mu_{\tilde{g}},
\end{align}
where $\tilde{\varphi}$ satisfies $\partial_i \tilde{\varphi}=-\frac{1}{2}\tilde{\varphi}\sum_{k=1}^{n}\tilde{Q}_{ikk}$ (see \cite{Xia13}*{Lemma 2.8}).
Then by Minkowski formula \eqref{equ:Minkow-capillary}, we have
\begin{align}\label{equ:I_n-1}
	\tilde{I}_{n-1}=\int_{\Sigma} H^F_{n-1} d \widetilde{\mu_F}=\int_{\Sigma} \tilde{u}H^F_{n} d \widetilde{\mu_F}=\int_{\mathcal{C}_{\omega_0}} \tilde{u}\tilde{F} d\mu_{{\mathcal{C}_{\omega_0}}}.
\end{align}
 From \cite{Xia-2017-convex,Xia13}, the anisotropic principal curvatures at $X(\xi)\in\Sigma$ are the reciprocals of  the eigenvalues of
 \begin{align*}
 	\tilde{\tau}_{ij}(\xi):=\tilde{\nabla}_{ij}\tilde{u}-\sum_{k=1}^{n}\frac{1}{2}\tilde{Q}_{ijk}\tilde{\nabla}_k\tilde{u}+\delta_{ij}\tilde{u}, \quad \xi \in\mathcal{C}_{\omega_0},
 \end{align*}
 then by divergence Theorem, we have 
 \begin{align}
 	n\tilde{I}_{n-2}  =&n\int_{\Sigma} H^F_{n-2} d \widetilde{\mu_F}=n\int_{\Sigma} \tilde{u}H^F_{n-1} d \widetilde{\mu_F}=\int_{\Sigma}\tilde{u} \frac{\sigma_1(\tilde{\tau}_{ij})}{\sigma_{n}(\tilde{\tau}_{ij})} d \widetilde{\mu_F}=\int_{\Sigma}\tilde{u} {\sigma_1(\tilde{\tau}_{ij})} H_n^Fd \widetilde{\mu_F}\nonumber
 	\\
 	=& \int_{\mathcal{C}_{\omega_0}}
 	 \tilde{u}\left(\tilde{\Delta} \tilde{u}+n \tilde{u}-\frac{1}{2}\sum_{i,k=1}^{n}\tilde{Q}_{ikk}\tilde{\nabla}_i\tilde{u}\right)
 	 \tilde{\varphi}d \mu_{\tilde{g}} \nonumber
 	\\
 	=&  \int_{\mathcal{C}_{\omega_0}}
 	\left(n \tilde{u}^2-\frac{1}{2}\tilde{u}\sum_{i,k=1}^{n}\tilde{Q}_{ikk}\tilde{\nabla}_i\tilde{u}-|\nabla \tilde{u}|_{\tilde{G}}^2\right) 
 	\tilde{\varphi}
 	-\tilde{u}\sum_{i=1}^{n}\tilde{\nabla}_i\tilde{u}\tilde{\nabla}_i\tilde{\varphi}
 	\,d \mu_{\tilde{g}}\nonumber
 	\\
 	&+\int_{\partial\mathcal{C}_{\omega_0}} \tilde{u}\cdot\tilde{\varphi}\cdot \tilde{g}(\tilde{\nabla}\tilde{u},e_n) d\mu_{\tilde{g}(\partial \mathcal{C}_{\omega_0})}\nonumber
 	\\
 		=&  \int_{\mathcal{C}_{\omega_0}}
 	\left(n \tilde{u}^2-\frac{1}{2}\tilde{u}\sum_{i,k=1}^{n}\tilde{Q}_{ikk}\tilde{\nabla}_i\tilde{u}-|\nabla \tilde{u}|_{\tilde{G}}^2\right) 
 	\tilde{\varphi}
 	+\tilde{u}\sum_{i,k=1}^{n}\frac{1}{2}\tilde{Q}_{ikk}\tilde{\varphi}\tilde{\nabla}_i\tilde{u}
 	\,d \mu_{\tilde{g}}\nonumber
 	\\
 	=&\int_{\mathcal{C}_{\omega_0}}
 	\left(n \tilde{u}^2-|\nabla \tilde{u}|_{\tilde{G}}^2\right) 
 	\tilde{\varphi}d \mu_{\tilde{g}}=\int_{\mathcal{C}_{\omega_0}}
 	\left(n \tilde{u}^2-|\nabla \tilde{u}|_{\tilde{G}}^2\right) 
 	\tilde{F}d\mu_{{\mathcal{C}_{\omega_0}}}.
 	\label{equ:I_n-2} 	
 \end{align}
 
 Therefore, from \eqref{equ:H^F_ndu=ds}, \eqref{equ:I_n-1}, and \eqref{equ:I_n-2}, we can derive 
 \begin{align*}
 	& \int_{\Sigma} H^F_n|X|_{\tilde{G}}^2 d \widetilde{\mu_F}-\frac{n+1}{\tilde{\omega}_n} \tilde{I}_{n-1}^2+n \tilde{I}_{n-2} \\
 	= & \int_{\mathcal{C}_{\omega_0}}\left(\tilde{u}^2+|\tilde{\nabla} \tilde{u}|_{\tilde{G}}^2\right) 
 	\tilde{F}d\mu_{{\mathcal{C}_{\omega_0}}}
 	-\frac{n+1}{\tilde{\omega}_n}\left(\int_{\mathcal{C}_{\omega_0}} \tilde{u} \tilde{F}d\mu_{{\mathcal{C}_{\omega_0}}}\right)^2
 	\\
 	&+\int_{\mathcal{C}_{\omega_0}}\left(n \tilde{u}^2-|\tilde{\nabla} \tilde{u}|_{\tilde{G}}^2\right) \tilde{F}d\mu_{{\mathcal{C}_{\omega_0}}} \\
 	= & (n+1)\left(\int_{\mathcal{C}_{\omega_0}}\tilde{ u}^2 \tilde{F}d\mu_{{\mathcal{C}_{\omega_0}}}-\frac{1}{\tilde{\omega}_n}\left(\int_{\mathcal{C}_{\omega_0}} \tilde{u} \tilde{F}d\mu_{{\mathcal{C}_{\omega_0}}}\right)^2\right) \\
 	= & (n+1) \int_{\mathcal{C}_{\omega_0}}(\tilde{u}-\bar{u})^2 \tilde{F}d\mu_{{\mathcal{C}_{\omega_0}}}\overset{\eqref{equ:L2-capillaary}}{=}(n+1)\tilde{\delta}_{2}(\Omega,\bar{u}\Omega_0)^2.
 \end{align*}
 where  $\bar{u}=\frac{\tilde{I}_{n-1}}{\tilde{\omega}_n}$.
 
 Then we complete the proof.
\end{proof}


\vskip 2mm  {\bf Acknowledgment.} 
The research of  JG was supported by NSF of Zhejiang province No. LQN26A010008.
The research of  GL was supported by NSFC No. 12261105.

\vskip 2mm
\textbf{Data Availability.} Data sharing is not applicable to this article as no datasets were generated or analysed during the current study.

\vskip 2mm
\textbf{Conflict of interest.} On behalf of all authors, the corresponding author states that there is no conflict of interest.

\section*{Reference}


\end{document}